\documentclass[11pt]{amsart}

\usepackage{amsmath, amsthm, amssymb, mathrsfs}
\usepackage[mathscr]{euscript}
\usepackage[left=3.5cm,top=3.5cm,right=3.5cm]{geometry}
\usepackage{color}
\usepackage{xcolor}

\usepackage{enumitem}
\definecolor{cadmiumgreen}{rgb}{0.0, 0.42, 0.24}
\usepackage[
  colorlinks,
  citecolor=cadmiumgreen,
  linkcolor=blue,
  filecolor=magenta,
  urlcolor=cyan,
  pdfstartview={FitV}
]{hyperref}
\usepackage[alphabetic,msc-links,nobysame,lite]{amsrefs}

\makeatletter
\def\bibtex@style{amsrn}
\def\parse@MR#1 (#2)#3\@nil{%
  \def\MR@url{https://mathscinet.ams.org/mathscinet-getitem?mr=#1}%
  \def\@tempd{#1}%
  \def\@tempe{#2}%
}
\makeatother

\newcommand{\bQ}{\mathbb{Q}}

\theoremstyle{definition}
\newtheorem{theorem}{Theorem}[section]
\newtheorem{corollary}[theorem]{Corollary}
\newtheorem{lemma}[theorem]{Lemma}
\newtheorem{proposition}[theorem]{Proposition}

\newtheorem{mainth}{Theorem}
\newtheorem{maincoro}[mainth]{Corollary}
\newtheorem{mainprop}[mainth]{Proposition}

\theoremstyle{definition}
\newtheorem{definition}[theorem]{Definition}
\newtheorem*{definition*}{Definition}

\newtheorem{remark}[theorem]{Remark}

\newtheorem{example}[theorem]{Example}

\renewcommand{\P}{\mathbb P}
\newcommand{\C}{\mathbb C}
\newcommand{\R}{\mathbb R}
\newcommand{\Z}{\mathbb Z}

\newcommand{\cC}{\mathcal{C}}
\newcommand{\Cc}{\cC}
\newcommand{\sT}{\mathscr{T}}
\newcommand{\sS}{\mathscr{S}}
\newcommand{\sR}{\mathscr{R}}
\newcommand{\sQ}{\mathscr{Q}}
\newcommand{\lto}{\longrightarrow}

\usepackage{tikz-cd}

\DeclareMathOperator{\supp}{supp}

\DeclareMathOperator{\Log}{Log}
\DeclareMathOperator{\Arg}{Arg}
\DeclareMathOperator{\aff}{aff}

\usepackage{stmaryrd}

\title[B\'ezout inequalities and projection formulas]{B\'ezout Inequalities and
Projection Formulas for Analytic and Tropical Currents}

\begin{author}[F. Babaee]{Farhad Babaee}
\address{School of Mathematics, University of Bristol}
  \email{farhad.babaee@bristol.ac.uk}
\end{author}

\begin{author}[T.C.~Dinh]{Tien-Cuong Dinh}
\address{National University of Singapore, Lower Kent Ridge Road 10,
Singapore 119076, Singapore}
\email{matdtc$@$nus.edu.sg }
\end{author}

\begin{author}[D.~Green-Tripp]{Daniel Green-Tripp}
\address{School of Mathematics, Fry Building, University of Bristol}
\email{daniel.greentripp@bristol.ac.uk}
\end{author}

\date{}
\begin{document}

\begin{abstract}
We prove a uniform B\'ezout inequality on compact K\"ahler manifolds,
bounding multiplicity-weighted intersection volumes, including
excess-dimensional components. This bounds isolated fixed points of
meromorphic correspondences on analytic subsets. Using the first two
authors' work on continuous superpotentials of tropical currents, we prove
a mass bound for intersections with arbitrary positive closed currents on
projective space. This yields a B\'ezout inequality for degrees of stable intersections
of positive tropical cycles, generalising a result of the third-named author
with Clarke, Dewar, Maxwell, Nixon, Ren, and Smith. We also identify
tropical graph pull-backs and push-forwards with the corresponding current
operations under monomial maps.
We also prove a projection formula for positive closed currents with
continuous superpotentials on compact K\"ahler manifolds, yielding an analytic proof
of the tropical projection formula for arbitrary lattice homomorphisms.
These formulas give complex counterparts of Allermann--Rau's tropical
projection formula for divisors and of the \(\delta\)-form calculus for
Lagerberg currents developed by Gubler--K\"unnemann and Mihatsch.
\end{abstract}

\maketitle
\setcounter{tocdepth}{1}
\tableofcontents

%%%%%%%%%%%%%%%%%%%%%%%%%%
\section{Introduction}\label{s:intro}

Classical B\'ezout-type inequalities bound the degrees of the components
of an intersection by the product of the degrees of the intersecting
varieties.  In this article we prove two inequalities of this kind, one for
analytic subsets of compact K\"ahler manifolds and one for tropical
currents.  We then compare push-forward and pull-back of tropical cycles
with the corresponding operations on tropical currents, and deduce
projection formulas.

\subsection*{A B\'ezout inequality for analytic currents}
Let \((X,\omega)\) be a compact K\"ahler manifold of dimension \(k\).  For
an analytic subset \(Y\subseteq X\) of pure dimension, write
\(\|Y\|:=\int_Y\omega^{\dim Y}\).

\begin{mainth}[See Theorem~\ref{t:main}]
\label{i:main}
Let \(Z_1,\ldots,Z_n\) be analytic subsets of \(X\), and let
\(Y_1,\ldots,Y_l\) be the irreducible components of dimension \(q\) of
\(Z_1\cap\cdots\cap Z_n\), with multiplicities \(m_1,\ldots,m_l\).  There
is a constant \(A>0\), depending only on \((X,\omega)\) and \(n\), such that
\[
\sum_{i=1}^l m_i\|Y_i\|\leq A\|Z_1\|\cdots\|Z_n\|.
\]
\end{mainth}

The components \(Y_i\) may have excess dimension.  Their multiplicities are
defined through the density theory of positive closed currents of the
second-named author and Sibony \cite{DS18}.  The point is that \(A\) does not depend on the
analytic sets.  Applied to graphs of correspondences, this gives the
following bound.

\begin{maincoro}[See Corollary~\ref{c:period}]
\label{i:period}
Let \(f\) be a dominant meromorphic correspondence from \(X\) to \(X\), and
let \(P\) be the set of isolated fixed points of \(f\).  There is a
constant \(A\), depending only on \((X,\omega)\), such that for every
analytic subset \(Z\subseteq X\) of pure dimension \(q\),
\[
\#(P\cap Z)\leq A\|Z\|\max_{0\leq p\leq q}\lambda_p,
\qquad
\lambda_p:=\int_Xf^*(\omega^p)\wedge\omega^{k-p}.
\]
\end{maincoro}

For an endomorphism of \(\P^k\) of algebraic degree \(d\), applying
Corollary~\ref{i:period} to its iterates bounds the number of periodic
points of period \(m\) lying on \(Z\) by \(A\|Z\|d^{qm}\), which is
optimal up to the constant.

\subsection*{A B\'ezout inequality for complex tropical currents}
A tropical cycle \(\cC\subseteq\R^k\) is a balanced integer-weighted
rational polyhedral complex
(Definition~\ref{d:toolkit-tropical-variety}). Its tropical current
\(\sT_\cC\) is a closed current on
the torus \(T=(\C^*)^k\), supported on \(\Log^{-1}(|\cC|)\)
\cites{Babaee,BH17}; see Appendix~\ref{s:toolkit}.  We write
\(\overline{\sT}_\cC\) for its extension by zero to \(\P^k\), and
\(\|\cdot\|_T\) for the mass in the torus defined in
Section~\ref{s:tropical}.

\begin{mainth}[See Theorem~\ref{t:tropical-bezout}]
\label{i:tropical-bezout}
Let \(\cC\) be a positively weighted tropical cycle of pure dimension
\(k-q\) in \(\R^k\), and let \(\sS\) be a positive closed current of
bidegree \((r,r)\) on \(\P^k\), with \(q+r\leq k\).  Then
\(\sT_\cC\wedge(\sS|_T)\) is a well-defined positive closed current on
\(T\), and
\[
\|\sT_\cC\wedge(\sS|_T)\|_T\leq\|\overline{\sT}_\cC\|\,\|\sS\|.
\]
\end{mainth}

Taking for \(\sS\) the extension of a second tropical current, and
identifying masses of tropical currents with tropical degrees, we obtain the
following inequality.

\begin{maincoro}[See Corollary~\ref{c:tropical-bezout-degree}]
\label{i:tropical-degree}
For positively weighted tropical cycles \(\cC\) and \(\cC'\) in \(\R^k\),
\[
\deg(\cC\cdot\cC')\leq\deg(\cC)\deg(\cC').
\]
\end{maincoro}

Corollary~\ref{i:tropical-degree} is a major generalisation of a result of
the third-named author and collaborators \cite{CDTMNRS26}*{Lemma~5.8}.
That result is the case in which \(\cC'\) has degree one, and it is used
there to bound the number of realisations of frameworks in combinatorial
rigidity theory.

\subsection*{Pull-back, push-forward and projection formulas}
A homomorphism of lattices \(A:N\to N'\) induces a monomial map
\(\Phi_A:T_N\to T_{N'}\) between the complex tori, with
\(\Log\circ\Phi_A=A_\R\circ\Log\).  Tropical cycles have a push-forward
\(A_*\) and a graph pull-back \(A^*\) \cites{GKM09,AllRau10,All12}.  We
show that these operations are realised by the corresponding operations on
tropical currents.  The pull-back of currents is defined through graphs in
toric compactifications; the required wedge products exist because tropical
currents have continuous superpotentials \cite{BD}.

\begin{mainth}[See Theorems~\ref{t:tropical-pullback}
and~\ref{t:tropical-pushforward}]
\label{i:compatibility}
Let \(A:N\to N'\) be a homomorphism of lattices of ranks \(n\) and \(m\).
\begin{enumerate}[label=\textup{(\alph*)}]
\item For every positive tropical cycle \(\cC'\) in \(N'_\R\) of pure
codimension \(q\leq n\),
\(\Phi_A^*\sT_{\cC'}=\sT_{A^*\cC'}\).
\item If \(A_\R\) is surjective, then
\((\Phi_A)_*\sT_\cC=\sT_{A_*\cC}\) for every positive tropical cycle
\(\cC\) in \(N_\R\) of pure dimension \(p\leq m\).
\end{enumerate}
\end{mainth}

By Smith normal form, after unimodular
monomial changes of coordinates in the source and the target, \(\Phi_A\)
becomes the diagonal map
\[
(z_1,\ldots,z_n)\longmapsto(z_1^{d_1},\ldots,z_r^{d_r},1,\ldots,1),
\qquad d_1\mid\cdots\mid d_r.
\]
The local computations therefore reduce to diagonal maps.  The lattice
indices in the tropical push-forward and pull-back appear as covering
degrees of monomial maps between the complex fibres of tropical currents,
and as degrees of the induced maps between their phase tori.

We also prove a projection formula for currents on compact
K\"ahler manifolds.  For a holomorphic map \(f:X\to Y\), let \(p_X,p_Y\)
be the projections of \(X\times Y\) and \(\Gamma_f\) the graph of \(f\), and
define the graph pull-back of a current \(S\) on \(Y\) by
\(f^*S:=(p_X)_*\bigl(p_Y^*S\wedge[\Gamma_f]\bigr)\).

\begin{mainprop}[See Proposition~\ref{c:analytic-projection}]
\label{i:analytic-projection}
Let \(f:X\to Y\) be a holomorphic map between compact K\"ahler manifolds.
Let \(\sT\) be a positive closed current of bidimension \((p,p)\) on \(X\),
and let \(S\) be a positive closed current of bidegree \((q,q)\) on \(Y\),
both with continuous superpotentials, where
\(0\leq q\leq p\leq\min\{\dim X,\dim Y\}\).  Then \(f^*S\) is a
well-defined positive closed current, and
\[
f_*(\sT\wedge f^*S)=(f_*\sT)\wedge S.
\]
\end{mainprop}

For smooth forms this is the classical projection formula.  Dinh,
Nguy\^en and Vu defined graph pull-backs of currents in this way and gave
the related identities for cohomology classes and for superpotentials
\cite{DNV18}*{\S4}; Proposition~\ref{i:analytic-projection} gives the
identity for the wedge products of the currents themselves.
Combining Theorem~\ref{i:compatibility} with
Proposition~\ref{i:analytic-projection}, we obtain a projection formula for
tropical currents (Corollary~\ref{c:analytic-tropical-projection}) and an
analytic proof of the tropical projection formula
\[
A_*\bigl(\cC\cdot A^*\cC'\bigr)=A_*\cC\cdot\cC'
\]
for every lattice homomorphism \(A\)
(Corollary~\ref{c:tropical-projection}).

These statements connect two lines of work.  In tropical intersection
theory, push-forwards of tropical cycles appear in
\cite{GKM09}*{Construction~2.24} and \cite{AllRau10}*{Definition~4.5}, and
Allermann and Rau proved the projection formula for tropical Cartier
divisors \cite{AllRau10}*{Proposition~4.8}.  The graph pull-back
and the projection formula for cycles are due to Allermann
\cite{All12}*{Definition~3.1 and Theorem~3.3}.  Flossmann deduced the
projection formula for tropical pull-backs from the projection formula in
the Chow cohomology of toric varieties \cite{Flo14}, and Katz related
tropical intersection theory to intersection theory on toric varieties
\cite{Kat12}; see also \cites{FS97,MS15}.  On the real side, Lagerberg
introduced superforms and supercurrents on \(\R^n\) and showed that
tropical cycles define closed positive supercurrents \cite{Lag12}.
Chambert-Loir and Ducros used these superforms to construct real
differential forms and currents on Berkovich analytic spaces
\cite{CLD23}; see the survey of Gubler \cite{Gub16}, where the push-forward
of a tropical cycle along an integral affine map satisfies the projection
formula \(\int_{F_*\cC}\alpha=\int_\cC F^*\alpha\) for superforms
\cite{Gub16}*{\S3}.  Gubler and K\"unnemann developed a tropical
intersection theory with smooth weights and the associated
\(\delta\)-forms, with push-forward, graph pull-back and projection
formulas \cite{GK17}*{\S\S1--2}.  Mihatsch developed a tropical
intersection formalism of forms and currents that allows arbitrary
polyhedra and smooth coefficients, and whose \(\delta\)-forms admit
pull-backs, push-forwards and an intersection product \cite{Mih23}; Cai
studied push-forwards and pull-backs of \(\delta\)-forms further
\cite{Cai23}.  Burgos Gil,
Gubler, Jell and K\"unnemann identified the invariant closed positive
currents on a complex toric variety with the closed positive Lagerberg
currents on its tropicalisation \cite{BGJK21}*{Theorem~B}.  Tropical
currents \cites{Babaee,BH17} are invariant closed positive currents of this
kind, and Theorem~\ref{i:compatibility} and its corollaries are complex
counterparts, for monomial maps of tori, of the real push-forward and
pull-back formulas above.

\subsection*{Organisation}
Section~\ref{s:analytic} proves Theorem~\ref{i:main} and
Corollary~\ref{i:period}.  Section~\ref{s:tropical} proves
Theorem~\ref{i:tropical-bezout} and Corollary~\ref{i:tropical-degree}.
Section~\ref{s:projection} treats pull-back, push-forward and projection
formulas.  The definitions and results on tropical currents used in
Sections~\ref{s:tropical} and~\ref{s:projection} are recalled in
Appendix~\ref{s:toolkit}.

\subsection*{Acknowledgements}
Tien Cuong Dinh is supported by the NUS grant A-8003576-00-00. Daniel Green Tripp is supported by EPSRC grant EP/W524414/1.

%%%%%%%%%%%%%%%%%%%%%%%%%%
\section{A B\'ezout Inequality for Analytic Currents} \label{s:analytic}

Let $X$ be a complex manifold of dimension $k$, and let
$Z_1,\ldots,Z_n$ be analytic subsets of dimensions
$q_1,\ldots,q_n$. The intersection $Z_1\cap\cdots\cap Z_n$ has irreducible
components of dimension at least $q_1+\cdots+q_n-(n-1)k$. Components of
larger dimension are the excess-dimensional components. We define their
multiplicities using the density theory of positive closed currents developed
by the second-named author and Sibony \cite{DS18}.

For an analytic subset $Y$ of pure dimension in a compact K\"ahler manifold
$(X,\omega)$, write
$$\|Y\|:=\int_Y \omega^{\dim Y}.$$
Our first result is the following uniform B\'ezout inequality.

\begin{theorem}[B\'ezout inequality] \label{t:main}
Let $X$ be a compact K\"ahler manifold of dimension $k$ and $\omega$ be a K\"ahler form on $X$. Let $Z_1,\ldots,Z_n$ be analytic subsets of $X$ of dimension $q_1,\ldots, q_n$ respectively. Let $q$ be an integer. Denote by $Y_1,\ldots, Y_l$ the irreducible components of dimension $q$ of $Z_1\cap\ldots\cap Z_n$ and $m_1,\ldots, m_l$ their multiplicities. Then there is a constant $A>0$ depending only on $(X,\omega)$ and $n$ such that
$$\sum_{i=1}^l m_i \|Y_i\|\leq A \|Z_1\|\ldots\|Z_n\|.$$
\end{theorem}

The point is that the constant is independent of the analytic sets. Applying
the theorem to the intersection of
$\Gamma_n\cap \pi_1^{-1}(Z)$ with the diagonal $\Delta\subseteq X\times X$,
where $\Gamma_n$ is the graph of $f^n$, gives a uniform dynamical consequence.

\proof
We recall here some results of the theory of density for currents, see \cite{DS18}*{Theorem~4.6}. Let $X$ be a compact K\"ahler manifold of dimension $n$ and $V$ a submanifold of dimension $m$ of $X$. Denote by $N_{V|X}$ the normal vector bundle and $A_\lambda:N_{V|X}\to N_{V|X}$ be the fibrewise multiplication by $\lambda\in \C^*$. Let $\sT$ be a positive closed $(p,p)$-current on $X$ with no mass on $V$. Let $\tau$ be a diffeomorphism from a neighbourhood of $V$ in $X$ to a neighbourhood of the zero section of $N_{V|X}$ (that we identify to $V$) which is identity on $V$ and induces the identity map on $N_{V|X}$. Then any cluster values of the family $(A_\lambda)_*(\tau_*(\sT))$ when $\lambda\to\infty$ is a positive closed $(p,p)$-current on the natural compactification $\overline {N_{V|X}}$ of $N_{V|X}$. Moreover, all of them belong to a same cohomology class and their masses are bounded by a constant times the mass of $\sT$. Furthermore, these tangent currents do not depend on the choice of $\tau$ and we can even choose $\tau$ a local map near a point of $V$.

We now apply this result to our setting. Denote by $\Delta$ the diagonal of $X^n$ which is isomorphic to $X$. Consider the positive closed current $\sT:=[Z_1]\otimes \cdots\otimes [Z_n]$ which is the current of integration on $Z_1\times \cdots \times Z_n$ and has no mass on $\Delta$. If we identify $\Delta$ with $X$, then the intersection of $Z_1,\ldots,Z_n$ is identified to the intersection between $Z_1\times \cdots\times Z_n$ with $\Delta$. From the above discussion, any tangent current $S$ of $\sT$ along $\Delta$ is defined by a combination of analytic sets with positive integer coefficients as it can be seen using local holomorphic coordinates where $\Delta$ is identified to a linear subspace and the normal vector bundle is trivial. We see that $S$ contains components $\widetilde Y_1,\ldots \widetilde Y_l$ of multiplicities $m'_1,\ldots, m'_l$ which intersect $\Delta$ on $Y_1,\ldots Y_l$. We have $m_i=m_i'\delta_i$, where $\delta_i$ is the multiplicity of the $Y_i$ in the intersection between $\widetilde Y_i$ with $\Delta$.
Since the degree of $\sT$, and hence the one of $S$, is bounded by a constant times $\|Z_1\|\ldots\|Z_n\|$. The result follows.
\endproof

We have the following corollary, see also \cite{DY25}, that can be applied to $f^n$ and give an upper bound on the isolated periodic points of $f$. It illustrate how B\'ezout inequality can be applied. 

\begin{corollary} \label{c:period}
Let $X$ be a compact K\"ahler manifold of dimension $k$ and $\omega$ be a K\"ahler form on $X$. Let $f$ be a dominant meromorphic correspondence from $X$ to $X$. Let $P$ be the set of isolated fixed points of $f$.
Then there is a constant $A$ depending only on $(X,\omega)$ such that if $Z$ is any analytic subset of pure dimension $q$ of $X$ we have
$$\#(P\cap Z) \leq A\|Z\| \max_{0\leq p\leq q} \lambda_p, \qquad \text{where} \quad \lambda_p:=\int_X f^*(\omega^p)\wedge \omega^{k-p}.$$
\end{corollary}

Denote by $\Gamma$ the graph of $f$ in $X^2$ which is an analytic set of pure dimension $k$. 
Recall that a fixed point of $f$ is a point $a$ outside the indeterminacy set of $f$ such that $(a,a)$ is an isolated intersection point between $\Gamma$ and the diagonal $\Delta$.

\proof 
Let $\pi_1, \pi_2$ be the canonical projections from $X^2$ to its factors. 
We can assume that $Z$ is irreducible and not contained in the indeterminacy set of $f$. Denote by $\Gamma^Z$ 
the union of irreducible components of $\pi_1^{-1}(Z)\cap \Gamma$ whose projection by $\pi_1$ is equal to $Z$. 
We can identify $P$ with a set of isolated points in the intersection of $\Gamma$ with $\Delta$. Therefore, the set $P\cap Z$ is identified to a set of isolated points in the intersection between $\Gamma^Z$ with $\Delta$. 
We now apply Theorem \ref{t:main} to $\Gamma^Z$ and $\Delta$. To get the corollary, it is enough to bound the degree of $\Gamma^Z$ by a constant times $\|Z\| \max_{0\leq p\leq q} \lambda_p$.  

We use the K\"ahler metric on $X^2$ given by $\pi_1^*(\omega)+\pi_2^*(\omega)$. 
Fix a non-empty small enough Zariski open subset $U$ of $Z$ over which $\Gamma^Z$ is an unramified covering.  
Then we have 
$$\|\Gamma^Z\| = \int_{\Gamma^Z} (\pi_1^*(\omega)+\pi_2^*(\omega))^q= \sum_{p=0}^q \int_U f^*(\omega^p) \wedge \omega^{q-p}.$$
Since $f^*(\omega^p)$ is smooth on $U$, we can define the positive current $f^*(\omega^p)\wedge [U]$. It is enough to show that its mass is bounded by a constant times $\lambda_p\|Z\|$. Recall that $\lambda_p$ is also the mass of $f^*(\omega^p)$ on $X$.  

By \cite{DS04}, there is a sequence of smooth positive closed forms $\Omega_m$ of mass bounded by a constant times $\lambda_p$ converging to a current $S\geq f^*(\omega^p)$ on $X$. Moreover, the convergence is locally uniform outside the singularities of $f^*(\omega^p)$, e.g. on $U$. We then deduce that 
$f^*(\omega^p)\wedge [U]$ is bounded by any limit of $\Omega_m\wedge [Z]$. The mass of the last one can be computed cohomologically and therefore is bounded by a constant times $\|\Omega_m\| \|Z\|$. We deduce that the mass of $f^*(\omega^p)\wedge [U]$ is bounded by a constant times $\lambda_p\|Z\|$. 
\endproof

\begin{remark}
When $f$ is an endomorphism of $\P^k$ of algebraic degree $d$ and $P_n$ is the set of its periodic points of period $n$,  Corollary~\ref{c:period} gives $\#(P_n \cap Z) \leq A \|Z\| d^{qn}$, which is optimal up to the constant $A$.
For the equidistribution of periodic points of endomorphisms of
$\P^k$, see \cite{DTDK25}.
\end{remark}

%%%%%%%%%%%%%%%%%%%%%%%%%%
\section{A B\'ezout Inequality for Complex Tropical Currents} \label{s:tropical}

We use the tropical currents \(\sT_\cC\) of
Definition~\ref{d:toolkit-tropical-current}, their extensions by zero
\(\overline{\sT}_\cC\) to compatible toric varieties
(Proposition~\ref{p:toolkit-compatible-models}), and the stable intersection
of Definition~\ref{d:stable-intersection}; these and the other results
needed below are recalled in Appendix~\ref{s:toolkit}.

The tropical degree of a tropical cycle, defined below, is the analogue in
tropical geometry of the projective degree in projective geometry.
Lemma~5.8 of Clarke, Dewar, Green-Tripp, Maxwell, Nixon, Ren, and Smith
\cite{CDTMNRS26} says that if $\Cc$ is any positive tropical cycle and
$\mathcal{L}$ is a positive tropical cycle of degree $1$, then
$\deg(\Cc\cdot\mathcal{L})\leq \deg(\Cc)$ (the right hand side being equal
to $\deg(\Cc)\deg(\mathcal{L})$). This result is used in the context of
combinatorial rigidity theory for bounding a count of realisations of
frameworks. As we will see below, Theorem~\ref{t:tropical-bezout}
generalises this result.

\begin{definition*}[Mass in the torus]
Put \(T:=T_{\Z^k}\cong(\C^*)^k\), and let \(\omega\) be the
Fubini--Study form on \(\P^k\), normalised by
\(\int_{\P^k}\omega^k=1\). For a positive closed current \(\sQ\) of
bidegree \((s,s)\) on \(T\), we define its \emph{mass in the torus} by
\[
\|\sQ\|_T:=\int_T\sQ\wedge\omega^{k-s}\in[0,+\infty].
\]
Let \(G_s\) be the Grassmannian of \(s\)-dimensional projective linear
subspaces of \(\P^k\), with its unitary-invariant probability measure
\(\nu_s\). By the projective form of Crofton's formula
\cite{Dem12}*{Chapter~III, Corollary~7.11, p.~170}
\(\omega^{k-s}=\int_{G_s}[L]\,d\nu_s(L)\) and the slice formula
\cite{BD}*{\S2.1},
\[
\|\sQ\|_T
=\int_{G_s}\bigl\|\sQ\wedge[L\cap T]\bigr\|\,d\nu_s(L).
\]
The slices are defined for almost every \(L\). Thus \(\|\sQ\|_T\) is
the average mass of the intersections with \(k-s\) generic hyperplanes.
For \(\sQ=[Z]\), with \(Z\subseteq T\) an algebraic subvariety of pure
dimension \(k-s\), the integrand counts the generic intersection points
with multiplicities.
\end{definition*}

\begin{theorem}[Tropical B\'ezout inequality] \label{t:tropical-bezout}
Let \(\cC\) be a positively weighted tropical cycle of pure dimension
\(k-q\) in \(\R^k\), and let \(\overline{\sT}_\cC\) be the
extension by zero of its tropical current to \(\P^k\). For every
positive closed current
\(\sS\) of bidegree \((r,r)\) on \(\P^k\), with \(q+r\leq k\),
the intersection
\[
\sQ:=\mathscr T_\cC\wedge(\sS|_T)
\]
is well-defined and positive closed on \(T\), and satisfies
\[
\|\sQ\|_T
\leq
\|\overline{\sT}_\cC\|\,\|\sS\|.
\]
The norms on the right are the masses on \(\P^k\).
\end{theorem}

\begin{lemma}[Regularisation in a fixed cohomology class]
\label{l:projective-regularisation}
Let \(\sS\) be a positive closed current of bidegree \((r,r)\) on
\(\P^k\). There exist smooth positive closed forms \(\sS_j\) such that
\[
\sS_j\lto\sS,\qquad
\{\sS_j\}=\{\sS\},\qquad
\|\sS_j\|=\|\sS\|.
\]
\end{lemma}

\begin{proof}
Choose smooth probability measures \(\mu_j\) on
\(\operatorname{Aut}(\P^k)\), concentrating at the identity, as in
\cite{DS09}*{\S2.1}, and set
\[
\sS_j:=\int_{\operatorname{Aut}(\P^k)}g^*\sS\,d\mu_j(g).
\]
These forms are smooth, positive and closed, and converge weakly to
\(\sS\); see \cite{DS09}*{Lemma~2.1.5 and Proposition~2.1.6}.
Note that the regularisation result in \cite{DS09} used here concerns
\(\P^k\), whereas Demailly \cite{Dem92} studies regularisation of closed
positive currents on compact complex manifolds in bidegree \((1,1)\),
allowing a controlled loss of positivity.
Every projective automorphism fixes the hyperplane class, which generates
the cohomology ring of \(\P^k\). Hence
\[
\{\sS_j\}
=\int_{\operatorname{Aut}(\P^k)}g^*\{\sS\}\,d\mu_j(g)
=\{\sS\}.
\]
Pairing with \(\omega^{k-r}\) gives the equality of masses.
\end{proof}

\begin{proof}[Proof of Theorem~\ref{t:tropical-bezout}]
Put \(\sR:=\overline{\sT}_\cC\),
\(a:=\|\sR\|\), and \(b:=\|\sS\|\).
If \(q=0\) or \(r=0\), the assertion reduces to multiplication by a
nonnegative constant and the mass inequality under restriction to \(T\).
Assume henceforth that \(q,r\geq1\).

By Lemma~\ref{l:projective-regularisation}, choose smooth positive closed
forms \(\sS_j\lto\sS\) with
\(\{\sS_j\}=\{\sS\}=b\{\omega^r\}\).
Each \(\sR\wedge\mathscr S_j\) is therefore a well-defined positive
closed current on \(\P^k\), and cohomology gives
\begin{equation}\label{e:bezout-smooth}
\|\sR\wedge\mathscr S_j\|_{\P^k}
=\langle\sR\wedge\mathscr S_j,\omega^{k-q-r}\rangle
=ab.
\end{equation}

Choose a smooth projective toric modification
\(\pi:X_\Sigma\lto\P^k\) whose fan refines the standard fan of
\(\P^k\) and is compatible with a subdivision of \(\cC\), as in
Proposition~\ref{p:toolkit-compatible-models}.
The refinement ensures that the identity lattice map induces a toric
morphism \(\pi\), hence a holomorphic map
\cite{CLS11}*{Theorem~3.3.4}, restricting to the identity on \(T\). By
Theorem~\ref{t:toolkit-csp-products}, the extension by zero
\(\mathscr R_\Sigma\) of \(\mathscr T_\cC\) has a continuous superpotential.

Since \(\pi\) is holomorphic, the smooth forms
\(\pi^*\mathscr S_j\) are positive closed, and
\[
\{\pi^*\mathscr S_j\}=\pi^*\{\sS\}
=b\{(\pi^*\omega)^r\}.
\]
Their masses with respect to a fixed K\"ahler form on \(X_\Sigma\) are
therefore uniformly bounded. After passing to a subsequence,
\(\pi^*\mathscr S_j\lto\widetilde{\sS}\) in the \(*\)-topology,
where \(\widetilde{\sS}\) is positive closed and
\(\widetilde{\sS}|_T=\sS|_T\).
Theorem~\ref{t:toolkit-csp-products}\textup{(a)} gives
\[
\mathscr R_\Sigma\wedge\pi^*\mathscr S_j
\lto
\mathscr R_\Sigma\wedge\widetilde{\sS}.
\]
Define
\(\sQ:=(\mathscr R_\Sigma\wedge\widetilde{\sS})|_T\).
This current is positive and closed, since the approximating products are
positive and closed. It is independent of the cluster limit: if two such
limits agree on \(T\), their difference vanishes there, and the defining
formula for the wedge product in \cite{DS10}*{\S3.3} shows that its product
with \(\mathscr R_\Sigma\) vanishes against every test form supported in
\(T\). Thus all cluster limits give the same restriction, and
\begin{equation}\label{e:bezout-torus}
(\sR\wedge\mathscr S_j)|_T
=(\mathscr R_\Sigma\wedge\pi^*\mathscr S_j)|_T
\lto\sQ.
\end{equation}
Interleaving two regularisations, and using the same regularisation on
another compatible model, shows that \(\sQ\) is independent of
these choices. This defines \(\mathscr T_\cC\wedge(\sS|_T)\).

For every compactly supported smooth function \(0\leq\chi\leq1\) on
\(T\), equations \eqref{e:bezout-smooth}--\eqref{e:bezout-torus} give
\[
\langle\sQ,\chi\omega^{k-q-r}\rangle
=\lim_{j\lto\infty}
\langle\sR\wedge\mathscr S_j,\chi\omega^{k-q-r}\rangle
\leq ab.
\]
Letting \(\chi\) increase to \(1\) proves the mass bound. The inequality
allows mass of the approximating products to accumulate on
\(\P^k\setminus T\).
\end{proof}

\begin{definition}[Tropical degree] \label{d:degree}
For \(0\leq q\leq k\), let \(L_q\subseteq\R^k\) be the tropicalisation of
\(H\cap(\C^*)^k\) for a generic \(q\)-dimensional linear subspace
\(H\subseteq\P^k\); this is the standard tropical linear space of dimension
\(q\), with all weights equal to one. We define the \emph{tropical degree}
of a tropical cycle \(\Cc_0\) of pure dimension zero in \(\R^k\) by
\[
\deg(\Cc_0):=\sum_{p\in|\Cc_0|}w_{\Cc_0}(p).
\]
For a tropical cycle \(\Cc\) of pure dimension \(k-q\) in \(\R^k\), define
\[
\deg(\Cc):=\deg(\Cc\cdot L_q),
\]
where \(\cdot\) denotes stable intersection. Note that we do not
assume any positivity.
\end{definition}

\begin{remark}
In \cite{CDTMNRS26}*{Definition~2.20}, the notation \(\Cc\cdot L_q\)
denotes the degree of the stable intersection, whereas in our notation
it denotes the stable intersection cycle itself. We write
\(\deg(\Cc\cdot L_q)\) for its degree.
\end{remark}

\begin{remark} \label{r:torus-mass}
Let \(\omega\) be the Fubini--Study form on \(\P^k\), normalised by
\(\int_{\P^k}\omega^k=1\).  Let \(\overline{\mathscr S}\) be a positive closed
current of bidegree \((q,q)\) on \(\P^k\) with no mass on the boundary
\(\P^k\setminus(\C^*)^k\), that is, the trace measure
\(\overline{\mathscr S}\wedge\omega^{k-q}\) does not charge the boundary.
This holds for the extension by zero of a positive closed current on
\((\C^*)^k\) whenever that extension is closed, for instance for
\(\overline{\mathscr T}_\Cc\).  If \(\mathscr S\) is the restriction of
\(\overline{\mathscr S}\) to \((\C^*)^k\), then
\[
\|\mathscr S\|_{T_{\Z^k}}=\|\overline{\mathscr S}\|.
\]
Indeed, the Crofton formula \(\omega^{k-q}=\int_{G_q}[H]\,d\nu_q(H)\) and the slice
formula of \cite{BD}*{\S2.1} give
\(\|\overline{\mathscr S}\|=\langle\overline{\mathscr S},\omega^{k-q}\rangle
=\int_{G_q}\|\overline{\mathscr S}\wedge[H]\|\,d\nu_q(H)\).  Applying the slice
formula to test functions supported in shrinking neighbourhoods of the
boundary shows that, for \(\nu_q\)-almost every \(H\), the measure
\(\overline{\mathscr S}\wedge[H]\) does not charge the boundary, so its mass
equals \(\|\mathscr S\wedge[H\cap(\C^*)^k]\|\).
\end{remark}

\begin{lemma} \label{l:degree-mass}
Let \(\Cc\) be a positively weighted tropical cycle of pure dimension
\(k-q\) in \(\R^k\).  Then
\[
\deg(\Cc)=\|\mathscr T_\Cc\|_{T_{\Z^k}}=\|\overline{\mathscr T}_\Cc\|.
\]
\end{lemma}

\begin{proof}
The second equality is Remark~\ref{r:torus-mass}.  By
the definition of torus mass, the first follows once we show that
\[
\|\mathscr T_\Cc\wedge[Z]\|=\deg(\Cc\cdot L_q),
\qquad Z:=H\cap(\C^*)^k,
\]
for generic \(H\in G_q\).  Fix such an \(H\); then \(Z\) is irreducible of
dimension \(q\) and its tropicalisation is \(L_q\).

Choose a smooth projective toric variety \(X_\Sigma\) compatible with
\(\Cc+L_q\) as in Proposition~\ref{p:toolkit-compatible-models}, and let
\(\overline Z\) be the closure of \(Z\) there.
Since \(H\) is generic, \(\overline{\mathscr T}_\Cc\wedge[\overline Z]\) has no
mass on \(X_\Sigma\setminus T_{\Z^k}\); thus, unlike in the proof of
Theorem~\ref{t:tropical-bezout}, no mass is lost on restriction to the torus:
\begin{equation}\label{e:degree-mass-1}
\|\mathscr T_\Cc\wedge[Z]\|
=\|\overline{\mathscr T}_\Cc\wedge[\overline Z]\|_{X_\Sigma}.
\end{equation}

By Theorem~\ref{t:toolkit-dynamical-tropicalisation},
\[
\mathscr S_m:=\frac1{m^{k-q}}\,\Phi_m^*[\overline Z]
\longrightarrow\overline{\mathscr T}_{L_q}
\qquad\text{as } m\to\infty.
\]
Since \(\Phi_m^*\) multiplies the class of every torus-invariant divisor by
\(m\), and these classes generate the cohomology ring of \(X_\Sigma\), each
\(\mathscr S_m\) is cohomologous to \([\overline Z]\).  As
\(\overline{\mathscr T}_\Cc\) has a continuous superpotential,
Theorem~\ref{t:toolkit-csp-products}\textup{(a)} gives
\(\overline{\mathscr T}_\Cc\wedge\mathscr S_m\to
\overline{\mathscr T}_\Cc\wedge\overline{\mathscr T}_{L_q}\).  The masses of
these positive measures on the compact manifold \(X_\Sigma\) depend only on
cohomology classes, so they are independent of \(m\), and
\begin{equation}\label{e:degree-mass-2}
\|\overline{\mathscr T}_\Cc\wedge[\overline Z]\|_{X_\Sigma}
=\|\overline{\mathscr T}_\Cc\wedge\overline{\mathscr T}_{L_q}\|_{X_\Sigma}.
\end{equation}

By Theorem~\ref{t:toolkit-csp-products}\textup{(b)}, the product is
\(\overline{\mathscr T}_{\Cc\cdot L_q}\), with no boundary mass.  The stable
intersection \(\Cc\cdot L_q\) is a finite set of points with multiplicities,
and the tropical current of a point is the normalised Haar measure on its
fibre, so the mass of \(\mathscr T_{\Cc\cdot L_q}\) is \(\deg(\Cc\cdot L_q)\).
Together with \eqref{e:degree-mass-1} and \eqref{e:degree-mass-2}, this gives
\(\|\mathscr T_\Cc\wedge[Z]\|=\deg(\Cc\cdot L_q)=\deg(\Cc)\).
\end{proof}

The following B\'ezout inequality generalises
\cite{CDTMNRS26}*{Lemma~5.8}, where \(\cC'\) is a tropical linear space,
hence \(\deg(\cC')=1\).

\begin{corollary}\label{c:tropical-bezout-degree}
Let \(\cC\) and \(\cC'\) be positively weighted tropical cycles of pure
dimensions \(k-q\) and \(k-r\), respectively, in \(\R^k\). Then
\[
\deg(\cC\cdot\cC')\leq\deg(\cC)\deg(\cC').
\]
\end{corollary}

\begin{proof}
If \(q+r>k\), then \(\cC\cdot\cC'=0\) by
Definition~\ref{d:stable-intersection}, and there is nothing to prove.
Assume \(q+r\leq k\), and apply Theorem~\ref{t:tropical-bezout} with
\(\sS:=\overline{\sT}_{\cC'}\), the extension by zero of
\(\sT_{\cC'}\) to \(\P^k\).  This current is positive and closed of
bidegree \((r,r)\), being the push-forward of the extension to a
compatible model (Proposition~\ref{p:toolkit-compatible-models}), and
\(\sS|_T=\sT_{\cC'}\).  Hence
\[
\|\sT_\cC\wedge\sT_{\cC'}\|_T
\leq
\|\overline{\sT}_\cC\|\,\|\overline{\sT}_{\cC'}\|.
\]
In the proof of Theorem~\ref{t:tropical-bezout} we may take the model
\(X_\Sigma\) compatible with \(\cC+\cC'\).  There
\(\widetilde{\sS}\) and the extension by zero of \(\sT_{\cC'}\) agree on
\(T\); since the products are local,
Theorem~\ref{t:toolkit-csp-products}\textup{(b)} gives
\(\sT_\cC\wedge\sT_{\cC'}=\sT_{\cC\cdot\cC'}\).  Finally,
\(\cC\cdot\cC'\) is a positively weighted tropical cycle of pure
dimension \(k-q-r\), possibly zero, and Lemma~\ref{l:degree-mass},
applied to \(\cC\cdot\cC'\), \(\cC\) and \(\cC'\), identifies the three
masses with \(\deg(\cC\cdot\cC')\), \(\deg(\cC)\) and \(\deg(\cC')\).
\end{proof}
%%%%%%%%%%%%%%%%%%%%%%%%%%
\section{Projection Formulas for Tropical Currents}\label{s:projection}

We compare push-forward and pull-back for:
\begin{itemize}
\item \textbf{Tropical cycles:} push-forward \(A_*\) by lattice indices
\cite{AllRau10}*{Construction~7.3 and Corollary~7.4}, and pull-back
\(A^*\) by stable intersection with the graph
\cite{All12}*{Definition~3.1}.
\item \textbf{Currents:} direct images under maps proper on the support
and inverse images under
submersions; see \cite{Dem12}*{Chapter~I, \S\S2.C.1--2.C.2}.
Graph constructions for admissible singular currents are developed in
\cite{DS07}*{Theorem~1.1 and \S\S3--4}, \cite{DS09}*{\S5.1}, and
\cite{Tru13}*{\S1.1, Definitions~2--3}.
\end{itemize}
Using compatible toric compactifications, we prove agreement of the
current and tropical operations for monomial maps.

We begin with the simplest monomial map.  It already shows that a covering
degree enters push-forward and pull-back in different places.  The
tropical operations used here are defined in
Subsections~\ref{ss:tropical-pushforward}
and~\ref{ss:tropical-graph-pullback}; for this unramified covering, the
operations on currents are the classical direct and inverse images.

\begin{example}[The two-sheeted map]
\label{ex:two-sheeted}
Let \(N=N'=\Z\), let \(A(u)=2u\), and write
\[
L=\R,
\qquad
\tau=\{0\}.
\]
Thus \(\Phi_A:\C^*\to\C^*\) is given by \(\Phi_A(z)=z^2\).  Every
point of \(\C^*\) has precisely two inverse images, and the derivative
\(2z\) never vanishes on \(\C^*\).  Hence \(\Phi_A\) is an unramified
two-sheeted covering, or a \(2\)-covering map.

The associated tropical currents in \(T_N=\C^*\) are
\[
\mathscr T_L=[\C^*],
\qquad
\mathscr T_\tau
=
\int_{\eta\in S^1}[\{\eta\}]\,d\eta,
\]
where \(d\eta\) is normalised Haar probability measure. On point currents,
the direct and inverse images are
\[
(\Phi_A)_*[\{\eta\}]=[\{\eta^2\}],
\qquad
\Phi_A^*[\{\eta\}]
=
\sum_{\xi^2=\eta}[\{\xi\}].
\]
The squaring map preserves normalised Haar probability measure under
push-forward, while pull-back counts its two inverse points. For
\([\C^*]\), push-forward counts the two sheets of the covering, while
pull-back leaves this current unchanged. We therefore obtain
\[
\begin{aligned}
(\Phi_A)_*\mathscr T_L&=2\mathscr T_L,
&\Phi_A^*\mathscr T_L&=\mathscr T_L,\\
(\Phi_A)_*\mathscr T_\tau&=\mathscr T_\tau,
&\Phi_A^*\mathscr T_\tau&=2\mathscr T_\tau.
\end{aligned}
\]

We will observe below that the definitions of tropical push-forward and
pull-back yield the corresponding identities
\[
\begin{aligned}
A_*[L]&=2[L], & A^*[L]&=[L],\\
A_*[\tau]&=[\tau], & A^*[\tau]&=2[\tau].
\end{aligned}
\]
Indeed, push-forward along \(L\) records the index
\([\Z:2\Z]=2\), whereas the associated lattice of the point is the zero
lattice and has index \(1\). Pull-back along \(L\) has no normal lattice
factor, while pull-back at \(\tau\) records the index \(2\) in its normal
lattice \(\Z\).
\end{example}

\subsection{Tropical push-forward and stable intersection}
\label{ss:tropical-pushforward}

Let \(N\) and \(N'\) be lattices of ranks \(n\) and \(m\), respectively,
and fix a lattice homomorphism
\[
A:N\longrightarrow N'.
\]
Use the notation of Definition~\ref{d:toolkit-tropical-current} and write
\(A_\R:=1_\R\otimes A:N_\R\to N'_\R\).
The image of a rational polyhedron \(\sigma\) has associated lattice
\[
N'_{A_\R(\sigma)}:=A_\R(H_\sigma)\cap N'.
\]

Let \(\Cc\) be a pure \(p\)-dimensional weighted rational polyhedral
complex.  After a subdivision, we may assume that the images of its cells
form a polyhedral complex.  A \(p\)-dimensional cell \(\sigma\) contributes
to its image only
when
\[
\dim A_\R(\sigma)=p,
\]
or equivalently, when \(A_\R|_{H_\sigma}\) is injective.  In that case its
weight is multiplied by the finite lattice index
\[
[N'_{A_\R(\sigma)}:A(N_\sigma)].
\]
If the rank drops on \(\sigma\), its image has dimension less than \(p\)
and hence contributes zero to the \(p\)-dimensional push-forward.

\begin{definition}[Tropical push-forward]
\label{d:tropical-pushforward}
For the lattice homomorphism \(A:N\to N'\) fixed above, define
\[
A_*\Cc
:=
\sum_{\substack{\sigma\in\Cc,\ \dim\sigma=p\\
                 \dim A_\R(\sigma)=p}}
w_\Cc(\sigma)
[N'_{A_\R(\sigma)}:A(N_\sigma)]
[A_\R(\sigma)],
\]
where contributions are summed when several source cells map onto the
same target cell.
\end{definition}

This is the standard tropical push-forward; see
\cite{AllRau10}*{Construction~7.3 and Corollary~7.4}.
For the fan case, see \cite{GKM09}*{Construction~2.24} and
\cite{AllRau10}*{Construction~4.2 and Definition~4.5}. The same lattice
index occurs in the toric push-forward of invariant cycles
\cite{FS97}*{proof of Proposition~2.7, equations~(2.6)--(2.7)}.

Stable intersection of tropical cycles is defined in
Definition~\ref{d:stable-intersection}.  In particular, two rational
affine subspaces whose directions span the ambient space intersect
transversely, with multiplicity given by~\eqref{e:stable-transverse}; if
their directions do not span, their stable intersection is zero.

\subsection{The tropical graph pull-back}
\label{ss:tropical-graph-pullback}

Ordinary inverse image does not in general preserve codimension.  The
tropical pull-back corrects this by using stable intersection with the
graph.  Put
\[
\gamma_A:N_\R\longrightarrow N_\R\times N'_\R,
\qquad
\gamma_A(x)=(x,A_\R x),
\]
and let
\[
\Gamma_{A_\R}:=\gamma_A(N_\R).
\]
The map \(\gamma_A\) is an integral isomorphism onto its graph for every
\(A\), because the first projection is its inverse.  In particular, the
projection of a graph cell back to \(N_\R\) contributes no lattice factor.

\begin{definition}[Tropical graph pull-back]
\label{d:tropical-graph-pullback}
Let \(p_1\) and \(p_2\) denote the projections from
\(N_\R\times N'_\R\).  For a tropical cycle \(\Cc'\) in \(N'_\R\), define
\[
A^*\Cc'
:=
(p_1)_*
\bigl(
[\Gamma_{A_\R}]
\mathbin{\cdot}
(N_\R\times\Cc')
\bigr).
\]
This is Allermann's graph pull-back
\cite{All12}*{Definition~3.1}, built from stable intersection and tropical
push-forward.
\end{definition}

The cellwise normal-lattice factor is useful below.  Let
\(\tau\subseteq N'_\R\) be a cell of codimension \(q\), and set
\[
K_\tau:=A_\R^{-1}(H_\tau).
\]
The inverse image has the expected codimension \(q\) precisely when
\begin{equation}\label{e:expected-codimension}
A_\R(N_\R)+H_\tau=N'_\R.
\end{equation}
Equivalently, the induced injective map of normal lattices
\[
\overline A_\tau:
N/(K_\tau\cap N)
\longrightarrow
N'/N'_\tau
\]
has finite cokernel.  When \eqref{e:expected-codimension} holds and
\(A_\R^{-1}(\tau)\neq\varnothing\), the contribution of
\(w[\tau]\) is
\begin{equation}\label{e:tropical-pullback-cell}
A^*(w[\tau])
=
w\,[N':A(N)+N'_\tau]\,[A_\R^{-1}(\tau)].
\end{equation}
If the normal rank drops, the ordinary inverse image has excess dimension,
whereas the graph pull-back of the prescribed codimension is zero.  Thus
the graph definition includes both the expected-dimensional formula and
the excess-dimensional case without an additional convention.

\subsection{Direct images, inverse images, and graph formulas}

We briefly recall the analogous constructions for currents.  Let
\(f:X\to Y\) be a smooth map.  If a current \(\sT\) on \(X\) is such that
\(f|_{\supp \sT}\) is proper, its direct image is defined by
\begin{equation}\label{e:current-direct-image}
\langle f_*\sT,\varphi\rangle
:=
\langle \sT,f^*\varphi\rangle
\end{equation}
for compactly supported test forms \(\varphi\) on \(Y\).  Properness is
needed because \(f^*\varphi\) need not have compact support.  If \(f\) is
a submersion, integration along the fibres sends compactly supported test
forms on \(X\) to test forms on \(Y\), and one can define the inverse image
of an arbitrary current \(S\) by
\begin{equation}\label{e:current-inverse-image}
\langle f^*S,\psi\rangle
:=
\langle S,f_*\psi\rangle.
\end{equation}
These constructions are recalled in
\cite{Dem12}*{Chapter~I, \S\S2.C.1--2.C.2}. For direct images of closed positive currents and their Lelong
numbers, see \cite{Dem82}.
They are compatible with \(d\) and, in the holomorphic setting, with type
and positivity.  A submersion is sufficient for pulling back every
current, but it is not necessary for a particular current.

For a meromorphic map \(f:X\dashrightarrow Y\) between compact complex
manifolds, let \(\Gamma_f\subseteq X\times Y\) be the closure of its graph
and let \(p_X,p_Y\) be the projections. Write \([\Gamma_f]\) for the positive
closed current of integration over \(\Gamma_f\). Whenever the indicated products
of currents are admissible, the graph formulas are
\begin{align}
f^*S
&:=
(p_X)_*
\bigl(p_Y^*S\wedge[\Gamma_f]\bigr),
\label{e:meromorphic-graph-pull}\\
f_*\sT
&:=
(p_Y)_*
\bigl(p_X^*\sT\wedge[\Gamma_f]\bigr).
\label{e:meromorphic-graph-push}
\end{align}
For graph constructions associated with meromorphic transforms, see
\cite{DS07}*{\S4}. Pull-backs by dominant meromorphic maps are studied
in \cite{DS09}*{\S5.1} on projective space and in
\cite{Tru13}*{\S1.1, Definitions~2--3} on compact K\"ahler manifolds.
Thus graph pull-back is not defined for every singular current merely
because the graph exists: the wedge product is the admissibility
condition.  On compact manifolds the graph projections are proper, so no
additional properness hypothesis is required after the wedge has been
formed.  When \(f\) is holomorphic, these formulas agree with the usual
pull-back or push-forward whenever the corresponding classical operation
is defined.

Continuous superpotentials provide the admissibility needed here.  Assume
now that \(X\) and \(Y\) are compact K\"ahler manifolds and that the sums
of bidegrees do not exceed the dimension of \(X\times Y\).  If \(S\),
respectively \(\sT\), is a positive closed current with continuous
superpotential, then its pull-back by the product projection \(p_Y\),
respectively \(p_X\), again has a continuous superpotential
\cite{DNV18}*{Lemma~2.2}. Its wedge with \([\Gamma_f]\) is therefore
well-defined; see \cite{DNV18}*{Theorem~1.2} and
\cite{BD}*{Theorem~2.4}.  This is the mechanism used below for tropical
currents.

Continuity of superpotentials provides the regularity needed
to define the operations in the projection formula below.

\begin{proposition}[Analytic projection formula]
\label{c:analytic-projection}
Let \(f:X\to Y\) be a holomorphic map between compact K\"ahler
manifolds. Let \(\sT\) be a positive closed current of bidimension
\((p,p)\) on \(X\), and let \(S\) be a positive closed current of
bidegree \((q,q)\) on \(Y\), both with continuous superpotentials.
Assume \(0\leq q\leq p\leq\min\{\dim X,\dim Y\}\).
Writing \(p_X,p_Y\) for the product projections, define
\[
f^*S:=(p_X)_*\bigl(p_Y^*S\wedge[\Gamma_f]\bigr).
\]
Then this graph pull-back is well-defined and positive closed, and
\[
f_*(\sT\wedge f^*S)=(f_*\sT)\wedge S.
\]
\end{proposition}

\begin{proof}
The graph product is well-defined and positive because \(p_Y^*S\) has a
continuous superpotential by \cite{DNV18}*{Lemma~2.2}, and we may apply
\cite{DNV18}*{Theorem~1.2}. For a smooth form \(\omega\) on \(Y\), the
map \(\gamma(x)=(x,f(x))\) satisfies
\(p_Y\circ\gamma=f\) and \(p_X\circ\gamma=\operatorname{id}_X\), and hence
\[
p_Y^*\omega\wedge[\Gamma_f]
=p_X^*(f^*\omega)\wedge[\Gamma_f].
\]
Thus the graph pull-back of \(\omega\) is its usual smooth pull-back.
The classical projection formula follows by duality: for every test form
\(\varphi\) of the appropriate degree,
\[
\langle f_*(\sT\wedge f^*\omega),\varphi\rangle
=\langle \sT,f^*(\omega\wedge\varphi)\rangle
=\langle f_*\sT,\omega\wedge\varphi\rangle.
\]

If \(q=0\), the assertion is immediate. Otherwise choose smooth real
closed forms \(S_j\to S\) SP-uniformly by
\cite{DS10}*{Proposition~3.2.8}. Their pull-backs \(p_Y^*S_j\) converge
SP-uniformly to \(p_Y^*S\). Indeed, the proof of
\cite{DNV18}*{Lemma~2.2} identifies the corresponding superpotentials
by composition with \((p_Y)_*\), which sends \(*\)-bounded sets to
\(*\)-bounded sets. Therefore \cite{DS10}*{Theorem~3.3.2} gives
\[
p_Y^*S_j\wedge[\Gamma_f]\longrightarrow
p_Y^*S\wedge[\Gamma_f]
\quad\text{in the }*\text{-topology}.
\]
Proper push-forward yields \(f^*S_j\to f^*S\) in that topology. Applying
the same theorem first with the fixed continuous-superpotential factor
\(\sT\), and then with the SP-uniformly convergent factors \(S_j\), gives
\[
\sT\wedge f^*S_j\longrightarrow \sT\wedge f^*S,
\qquad
(f_*\sT)\wedge S_j\longrightarrow(f_*\sT)\wedge S.
\]
Passing to the limit in the smooth projection formula proves the claim.
\end{proof}

\subsection{Monomial maps: Smith factors}

Choose bases \(e_1,\ldots,e_n\) of \(N\) and
\(e'_1,\ldots,e'_m\) of \(N'\), and write
\[
A(e_i)=\sum_{j=1}^m a_{ji}e'_j.
\]
The bases identify \(T_N\simeq(\C^*)^n\) and
\(T_{N'}\simeq(\C^*)^m\), and similarly for the compact phase tori.
The lattice map \(A\) induces the monomial map and its compact phase map
\[
\Phi_A:T_N\longrightarrow T_{N'},
\qquad
\rho_A:S_N\longrightarrow S_{N'}.
\]
In the chosen coordinates,
\begin{equation}\label{e:monomial-map-coordinates}
\Phi_A(z_1,\ldots,z_n)
=
\left(
\prod_{i=1}^n z_i^{a_{1i}},
\ldots,
\prod_{i=1}^n z_i^{a_{mi}}
\right).
\end{equation}
With the conventions of Appendix~\ref{s:toolkit}, we have
\[
\Log\circ\Phi_A=A_\R\circ\Log,
\qquad
\Arg\circ\Phi_A=\rho_A\circ\Arg.
\]

\subsubsection{Smith normal form}
\label{ss:smith-normal-form}

Consider a matrix \(B\in M_{a\times b}(R)\), where \(R\) is a commutative
ring with identity.  Recall that, when \(R\) is a field, Gaussian
elimination consists of invertible elementary row operations.  Gathering
their elementary matrices into one matrix \(U\in\operatorname{GL}_a(R)\)
gives
\[
UB=\operatorname{RREF}(B),
\]
where \(\operatorname{RREF}(B)\) is the reduced row-echelon form of \(B\).

Roughly speaking, Smith normal form is obtained similarly by allowing both
left and right operations, without multiplying a row or column by a
nonunit.  Thus one seeks
\[
U\in\operatorname{GL}_a(R),
\qquad
V\in\operatorname{GL}_b(R)
\]
such that \(UBV\) is diagonal.  This need not be possible over an arbitrary
ring, but it is possible over every principal ideal domain
\cite{Sta16}*{Introduction and Theorem~2.1\textup{(4)}}.

For \(R=\Z\), the permitted operations are: interchanging two rows or
columns; adding an integer multiple of one row or column to another; and
multiplying a row or column by \(-1\).  Hence, if
\(r=\operatorname{rank}_\bQ(B)\), there are unimodular integer matrices
\[
U\in\operatorname{GL}_a(\Z),
\qquad
V\in\operatorname{GL}_b(\Z)
\]
such that
\[
UBV
=
\Lambda:=
\operatorname{diag}_{a\times b}
(d_1,\ldots,d_r,0,\ldots,0),
\qquad
0<d_1\mid\cdots\mid d_r.
\]
Both \(U,V\) and their inverses have integer entries, so this reduction
never divides by a nonunit integer.

If \(B\) represents a lattice map \(N\to N'\), Smith normal form is a
change of integral bases in the source and target.  It gives
\[
\operatorname{coker}(B)
\simeq
\bigoplus_{i=1}^{r}\Z/d_i\Z
\oplus
\Z^{\,\operatorname{rank}N'-r}.
\]
In particular, if \(B\) is injective between rank-\(p\) lattices, then
\[
[N':B(N)]=d_1\cdots d_p.
\]
Stanley records the cokernel description in
\cite{Sta16}*{Theorem~2.3}; his Theorem~2.4 identifies
\(d_1\cdots d_j\) with the greatest common divisor of the
\(j\times j\) minors.

\begin{lemma}[Smith factors and the push-forward multiplicity]
\label{l:smith-pushforward}
Let \(H\subseteq N_\R\) be a \(p\)-dimensional rational subspace such that
\(A_\R|_H\) is injective, and put \(G=A_\R(H)\).  If
\(d_1\mid\cdots\mid d_p\) are the Smith invariant factors of
\[
A_H:H\cap N\longrightarrow G\cap N',
\]
then
\[
[G\cap N':A(H\cap N)]
=d_1\cdots d_p
\]
and
\[
A_*[H]=(d_1\cdots d_p)[G].
\]
\end{lemma}

\begin{proof}
The two lattices have rank \(p\).  Smith normal form identifies the
cokernel of \(A_H\) with
\(\bigoplus_{i=1}^p\Z/d_i\Z\), whose order is
\(d_1\cdots d_p\).  This is exactly the index in
Definition~\ref{d:tropical-pushforward}.
\end{proof}

\begin{lemma}[Finite torus maps and Haar measure]
\label{l:finite-torus-haar}
Let \(N,N'\) be rank-\(p\) lattices and let \(A:N\to N'\) be injective.
If \(d_1\mid\cdots\mid d_p\) are its Smith factors, put
\[
D:=[N':A(N)]=\prod_{i=1}^p d_i.
\]
When \(p=0\), both lattices are trivial and \(D=1\).

\begin{enumerate}[label=\textup{(\alph*)},leftmargin=*]
\item The monomial map \(\Phi_A:T_N\to T_{N'}\) is an unramified covering
of degree \(D\), and
\[
(\Phi_A)_*[T_N]=D[T_{N'}],
\qquad
\Phi_A^*[T_{N'}]=[T_N].
\]
For every \(y\in T_{N'}\),
\[
\Phi_A^*[\{y\}]
=
\sum_{x\in\Phi_A^{-1}(y)}[\{x\}].
\]

\item The phase map \(\rho_A:S_N\to S_{N'}\) is a covering of degree
\(D\).  If \(\mu,\mu'\) are normalised Haar probability measures, then
\[
(\rho_A)_*\mu=\mu'
\]
and, for every integrable function \(h\) on \(S_N\),
\[
\int_{S_{N'}}
\sum_{x\in\rho_A^{-1}(y)}h(x)\,d\mu'(y)
=
D\int_{S_N}h(x)\,d\mu(x).
\]
\end{enumerate}
\end{lemma}

\begin{proof}
\emph{To see Part~\textup{(a)}}, first suppose that the matrix of \(A\)
in integral bases is
\[
\Lambda=\operatorname{diag}(d_1,\ldots,d_p).
\]
Then
\[
\Phi_A(z_1,\ldots,z_p)
=
(z_1^{d_1},\ldots,z_p^{d_p}),
\]
which is an unramified \(D\)-sheeted covering.  The assertions concerning
fundamental and point currents follow by counting its sheets.

\emph{To see Part~\textup{(b)}}, the push-forward of normalised Haar
measure is a translation-invariant probability measure and hence equals
\(\mu'\).  The fibre-sum measure is translation invariant and has total
mass \(D\), which gives the integral formula.

Smith normal form reduces the general case to the diagonal case.
Its unimodular monomial changes of coordinates preserve fundamental
currents and normalised Haar measure.
\end{proof}

By Smith normal form, every monomial map is, after unimodular monomial
changes of coordinates in the source and the target, a diagonal map
\[
(z_1,\ldots,z_n)\longmapsto(z_1^{d_1},\ldots,z_r^{d_r},1,\ldots,1).
\]
The next example shows, for a diagonal map, which Smith factors enter the
push-forward and the pull-back.

\begin{example}[The diagonal map]
\label{ex:diagonal}
Let \(N=N'=\Z^2\) and
\[
A=
\begin{pmatrix}
2&0\\
0&3
\end{pmatrix},
\qquad
\Phi_A(z_1,z_2)=(z_1^2,z_2^3).
\]
For \(L=\R^2\) and \(\tau=\{0\}\), the formulas analogous to
Example~\ref{ex:two-sheeted} are
\[
\begin{aligned}
A_*[L]&=6[L], & A^*[L]&=[L],\\
A_*[\tau]&=[\tau], & A^*[\tau]&=6[\tau],
\end{aligned}
\]
and
\[
\begin{aligned}
(\Phi_A)_*\mathscr T_L&=6\mathscr T_L,
&\Phi_A^*\mathscr T_L&=\mathscr T_L,\\
(\Phi_A)_*\mathscr T_\tau&=\mathscr T_\tau,
&\Phi_A^*\mathscr T_\tau&=6\mathscr T_\tau.
\end{aligned}
\]
Here \(\mathscr T_L=[(\C^*)^2]\), while
\[
\mathscr T_\tau
=
\int_{(\eta_1,\eta_2)\in(S^1)^2}
[\{(\eta_1,\eta_2)\}]\,d\eta_1\,d\eta_2.
\]
Here \(d\eta_1\,d\eta_2\) is the product normalised Haar probability measure.
The map is a six-sheeted covering, and its Smith factors are \(1\) and
\(6\).  As before, its phase map preserves
normalised Haar probability measure, so the six sheets occur in the
push-forward of the fundamental current and in the pull-back of the
point current, but not in the other two operations.

The same distinction can be seen on lines.  If
\(L_1=\R e_1\) and \(L_2=\R e_2\), then
\[
\begin{aligned}
A_*[L_1]&=2[L_1], & A^*[L_1]&=3[L_1],\\
A_*[L_2]&=3[L_2], & A^*[L_2]&=2[L_2],
\end{aligned}
\]
with the same coefficients for the corresponding tropical currents.
The push-forward factor lies along the line, whereas the pull-back factor
lies in its normal direction.  Finally, for
\[
\gamma=\R(e_1+e_2),
\qquad
\gamma'=\R(2e_1+3e_2),
\]
the vector \(2e_1+3e_2\) is primitive, and hence
\[
A_*[\gamma]=[\gamma'],
\qquad
A^*[\gamma']=6[\gamma],
\]
again with the same current identities.  Thus the relevant Smith factors
are those of the restricted associated-lattice map for push-forward and
of the normal-lattice map for pull-back; they are not obtained by simply
reading the diagonal entries of the full matrix.
\end{example}

\subsection{Compactified graph operations and the open tori}
\label{ss:compactified-graph-operations}

Let \(\Cc\subseteq N_\R\) and \(\Cc'\subseteq N'_\R\) be positive
tropical cycles of dimension \(p\leq m\) and codimension \(q\leq n\),
respectively.  Choose smooth projective fans \(\Sigma_0,\Sigma'\)
compatible with \(\Cc,\Cc'\), respectively, as in
Proposition~\ref{p:toolkit-compatible-models}.  Refine \(\Sigma_0\) by the cones
\[
\sigma_0\cap A_\R^{-1}(\sigma'),
\qquad
\sigma_0\in\Sigma_0,\quad \sigma'\in\Sigma',
\]
and take a smooth projective refinement \(\Sigma\).  The intermediate
fan is projective: one may add a strictly convex support function for
\(\Sigma_0\) to a small positive multiple of the pull-back of one for
\(\Sigma'\).  A smooth projective
refinement is then furnished by toric resolution
\cite{CLS11}*{Theorem~11.1.9}.  Thus \(\Sigma\) remains compatible with
\(\Cc\), and \(A\) is compatible with the two fans:
\[
A_\R(\sigma)\subseteq\sigma'
\quad\text{for suitable \(\sigma'\in\Sigma'\) and every \(\sigma\in\Sigma\).}
\]
Let
\[
j:T_N\hookrightarrow X_\Sigma,
\qquad
j':T_{N'}\hookrightarrow X_{\Sigma'}
\]
be the dense-torus inclusions.  Write
\(\overline{\mathscr T}_\Cc\) and
\(\overline{\mathscr T}_{\Cc'}\) for the trivial extensions of their
tropical currents, with continuous superpotentials by
Theorem~\ref{t:toolkit-csp-products}.

By the toric-morphism criterion \cite{CLS11}*{Theorem~3.3.4}, the monomial
map extends to a holomorphic toric morphism
\[
\overline\Phi_A:X_\Sigma\longrightarrow X_{\Sigma'}.
\]
It is proper because the source and target are projective.  Let
\[
\overline\Gamma_{\Phi_A}
\subseteq X_\Sigma\times X_{\Sigma'}
\]
be its graph and let \(p_1,p_2\) be the two projections.  Since
\(p_1|_{\overline\Gamma_{\Phi_A}}\) is an isomorphism, in the relevant
bidegrees we define currents on the open tori by
\begin{align}
(\Phi_A)_*\mathscr T_\Cc
&:=
j'^*(\overline\Phi_A)_*\overline{\mathscr T}_\Cc
\notag\\
&=
j'^*(p_2)_*
\bigl(
p_1^*\overline{\mathscr T}_\Cc
\wedge[\overline\Gamma_{\Phi_A}]
\bigr),
\label{e:compact-graph-push}\\
\Phi_A^*\mathscr T_{\Cc'}
&:=
j^*(p_1)_*
\bigl(
p_2^*\overline{\mathscr T}_{\Cc'}
\wedge[\overline\Gamma_{\Phi_A}]
\bigr).
\label{e:compact-graph-pull}
\end{align}
The graph products are admissible because the tropical factor has a
continuous superpotential.  The compactified map and the two graph
projections are proper.  Thus neither properness nor a submersion
hypothesis on the open monomial map is needed to define
\eqref{e:compact-graph-push}--\eqref{e:compact-graph-pull}.

The continuous-superpotential hypothesis in the next lemma ensures that
its graph products are admissible. We also write \(p_1,p_2\) for the
projections of \(T_N\times T_{N'}\). Although \(p_1\) is not proper on
the whole open product, the graph product is supported on
\(\Gamma_{\Phi_A}\), and \(p_1|_{\Gamma_{\Phi_A}}\) is an isomorphism.
Its push-forward is therefore well-defined: properness is needed only on
the support of the current.

\begin{lemma}[Restriction of the compactified graph]
\label{l:graph-restriction}
Let \(\overline{\mathscr S}\) be a positive closed current of bidegree
\((q,q)\), with continuous superpotential on \(X_{\Sigma'}\), where
\(q\leq n\), and put \(\mathscr S:=j'^*\overline{\mathscr S}\). Then
\begin{equation}\label{e:open-graph-pull}
j^*(p_1)_*
\bigl(
p_2^*\overline{\mathscr S}\wedge[\overline\Gamma_{\Phi_A}]
\bigr)
=
(p_1)_*
\bigl(
p_2^*\mathscr S\wedge[\Gamma_{\Phi_A}]
\bigr).
\end{equation}
If \(A_\R\) is surjective, the right-hand side is also the usual current
pull-back by the holomorphic submersion \(\Phi_A\).

If \(\Phi_A\) is proper on the support of \(\mathscr T_\Cc\), the
restriction of its compactified graph push-forward agrees with the direct
image defined by \eqref{e:current-direct-image}. Without that properness,
\eqref{e:compact-graph-push} still gives a well-defined graph
push-forward on the open target torus.
\end{lemma}

\begin{proof}
Put
\[
W:=T_N\times X_{\Sigma'},
\qquad
U:=T_N\times T_{N'}.
\]
Since \(\Phi_A\) is defined everywhere on \(T_N\) and takes its values in
\(T_{N'}\),
\[
\overline\Gamma_{\Phi_A}\cap W
=
\Gamma_{\Phi_A}
\subseteq U.
\]
The locality lemma for continuous-superpotential products
\cite{BD}*{Lemma~2.7} shows that the restriction to \(U\) of the graph product in
\eqref{e:open-graph-pull} is
\[
p_2^*\mathscr S\wedge[\Gamma_{\Phi_A}],
\]
and its restriction to \(W\) is supported in \(U\).  Proper push-forward
commutes with restriction to an open subset of the base, as follows
directly by testing against compactly supported forms.  This proves
\eqref{e:open-graph-pull}.  The submersion statement follows from
\cite{Dem12}*{Chapter~I, \S2.C.2}; see also
\cite{DS07}*{Theorem~1.1}.

For the direct-image assertion, restrict instead over
\(X_\Sigma\times T_{N'}\).  If a sequence in
\(\supp\mathscr T_\Cc\) approaches the toric boundary of \(X_\Sigma\)
while its image remains in a compact subset of \(T_{N'}\), then
\(\Phi_A|_{\supp\mathscr T_\Cc}\) is not proper.  Under the stated
properness hypothesis this cannot occur, so the graph product over the
open target is supported in \(T_N\times T_{N'}\).  Locality and
\eqref{e:current-direct-image} now identify its push-forward with the
usual direct image.
\end{proof}

The next two subsections identify the push-forward and pull-back currents
defined in \eqref{e:compact-graph-push}--\eqref{e:compact-graph-pull} with
the tropical currents associated to \(A_*\Cc\) and \(A^*\Cc'\), respectively.
These identities also show that the constructions on the open tori are
independent of the chosen compatible compactifications.
A second proof of both compatibility formulas is given in
Subsection~\ref{ss:alternative-proofs}.

\subsection{Pull-back of tropical currents}
\label{ss:tropical-current-pullback}

\begin{theorem}[Pull-back compatibility]
\label{t:tropical-pullback}
Let \(A:N\to N'\) be any lattice homomorphism, and let \(\Cc'\) be a
positive tropical cycle of pure codimension \(q\) in \(N'_\R\),
where \(q\leq n\).  Then
\begin{equation}\label{e:tropical-current-pullback}
\Phi_A^*\mathscr T_{\Cc'}
=
\mathscr T_{A^*\Cc'}.
\end{equation}
Here the left-hand side is the graph pull-back
\eqref{e:compact-graph-pull}, and the right-hand side uses the tropical
graph pull-back of Definition~\ref{d:tropical-graph-pullback}.
\end{theorem}

\begin{proof}
Put \(\mathscr R:=\mathscr T_{N_\R\times\Cc'}\) and
\(D:=(N_\R\times\Cc')\cdot\Gamma_{A_\R}\).
The quotient lattice of \(\Gamma_{A_\R}\) is naturally identified with
\(N'\) by \([(u,v)]\mapsto v-A(u)\).  Thus the defining fibre
integral of its tropical current is
\[
\mathscr T_{\Gamma_{A_\R}}
=
\int_{S_{N'}}[\Gamma_{\eta\Phi_A}]\,d\mu(\eta).
\]
Here \(\mu\) is normalised Haar probability measure on \(S_{N'}\), and
\(\Gamma_{\eta\Phi_A}\) is the graph of \(z\mapsto\eta\Phi_A(z)\).
For \(h_\eta(z,z')=(z,\eta z')\), phase invariance gives
\((h_\eta)_*\mathscr R=\mathscr R\), and \(p_1\circ h_\eta=p_1\).  Naturality of the
wedge product under this automorphism and
Lemma~\ref{l:graph-restriction} therefore give
\[
(p_1)_*\bigl(\mathscr R\wedge[\Gamma_{\eta\Phi_A}]\bigr)
=
(p_1)_*\bigl(\mathscr R\wedge[\Gamma_{\Phi_A}]\bigr)
=
\Phi_A^*\mathscr T_{\Cc'}.
\]
Here it is the projected products that agree; the two products before
applying \((p_1)_*\) need not agree.

Choose a common compatible smooth projective toric compactification
dominating the product compactification used above. By locality, its
graph products have the same open restrictions. The trivial extension of \(\mathscr R\) has a continuous superpotential.  The
phase translates of the compactified graph form a continuous family of
positive closed currents of uniformly bounded mass.  Their Haar average
is the trivial extension of \(\mathscr T_{\Gamma_{A_\R}}\): the identity
holds on the open torus by the displayed fibre integral, and each side
has no mass on the toric boundary. Linearity and
Theorem~\ref{t:toolkit-csp-products}\textup{(a)}, with this fixed
continuous-superpotential factor, allow the Haar integral to pass through the
wedge product.  On the open torus, \(p_1\) is proper on
\(\Log^{-1}(\Gamma_{A_\R})\), which contains all these products'
supports: a compact set of source points bounds both logarithmic
coordinates, and the phase tori are compact.  Hence averaging the
projected identity gives
\[
\Phi_A^*\mathscr T_{\Cc'}
=
(p_1)_*\bigl(\mathscr R\wedge\mathscr T_{\Gamma_{A_\R}}\bigr)
=
(p_1)_*\mathscr T_D,
\]
where the last equality is Theorem~\ref{t:toolkit-csp-products}\textup{(b)}.

We identify the last current directly from its defining fibre integrals.
For a top-dimensional cell \(\delta\) of \(D\), put
\(\gamma=p_1(\delta)\).  Since \(\delta\subseteq\Gamma_{A_\R}\),
\[
H_\delta\cap(N\oplus N')
=
\{(u,A(u)):u\in H_\gamma\cap N\}.
\]
Thus each affine complex fibre over \(\delta\) maps biholomorphically
under \(p_1\) onto the corresponding fibre over \(\gamma\).
The induced homomorphism of quotient phase tori is surjective and
pushes normalised Haar measure to normalised Haar measure.  Integrating
these degree-one fibre identities gives
\((p_1)_*\mathscr T_\delta=\mathscr T_\gamma\).
Summing with the weights of \(D\) gives
\((p_1)_*\mathscr T_D=\mathscr T_{A^*\Cc'}\) by
Definition~\ref{d:tropical-graph-pullback}, without invoking the later
push-forward compatibility theorem.
\end{proof}

The Smith interpretation of the cell factor in
\eqref{e:tropical-pullback-cell} is immediate.  Under the hypotheses of
that formula, if \(s_1\mid\cdots\mid s_q\) are the Smith factors of
\[
\overline A_\tau:
N/(K_\tau\cap N)\longrightarrow N'/N'_\tau,
\]
then
\begin{equation}\label{e:normal-pullback-index}
[N':A(N)+N'_\tau]
=
\prod_{j=1}^q s_j,
\qquad
w_{A^*\Cc'}(A_\R^{-1}(\tau))
=
w_{\Cc'}(\tau)\prod_{j=1}^q s_j.
\end{equation}
Indeed, in Smith coordinates the induced map of normal phase tori is
\[
(z_1,\ldots,z_q)
\longmapsto
(z_1^{s_1},\ldots,z_q^{s_q}).
\]
Lemma~\ref{l:finite-torus-haar} and Fubini's theorem give precisely the
factor \(\prod_j s_j\). If this normal rank is less than \(q\), the
associated affine-span stable graph intersection is zero. In particular,
when \(A_\R\) is surjective every cell
has the expected codimension and \(\Phi_A^*\) in
\eqref{e:tropical-current-pullback} is the ordinary submersion pull-back.

For fans, Fulton--Sturmfels' dominant pull-back formula
\cite{FS97}*{Proposition~2.7} and graph-displacement formula
\cite{FS97}*{Corollary~3.7} independently give the same normal index.

\subsection{Push-forward of tropical currents}
\label{ss:tropical-current-pushforward}

Push-forward has one additional feature: cells on which the rank drops
must disappear as currents, not only by combinatorial convention.

\begin{theorem}[Push-forward compatibility]
\label{t:tropical-pushforward}
Assume that \(A_\R:N_\R\to N'_\R\) is surjective.  Let \(\Cc\) be a
positive tropical cycle of pure dimension \(p\leq m\).  Then
the compactified graph push-forward satisfies
\begin{equation}\label{e:tropical-current-pushforward}
(\Phi_A)_*\mathscr T_\Cc
=
\mathscr T_{A_*\Cc}.
\end{equation}
No properness assumption on \(\Phi_A|_{\supp\mathscr T_\Cc}\), and no
injectivity assumption on the individual cells, is required.
\end{theorem}

\begin{proof}
After subdividing, assume that the images of the source cells form a
polyhedral complex.  Let \(\varphi\) be a compactly supported smooth
\((p,p)\)-form on the open target, and extend it by zero to a smooth form
\(\widetilde\varphi\) on the compact target.  By definition of proper
push-forward,
\[
\left\langle j'^*(\overline\Phi_A)_*
\overline{\mathscr T}_\Cc,\varphi\right\rangle
=
\left\langle\overline{\mathscr T}_\Cc,
\overline\Phi_A^*\widetilde\varphi\right\rangle.
\]
The trivial extension \(\overline{\mathscr T}_\Cc\) has no mass on the
source boundary.  We may therefore evaluate this pairing using the
open-torus fibre decomposition of \(\mathscr T_\Cc\), even when
\(\Phi_A^*\varphi\) does not have compact support there.  The integrals
are absolutely convergent because the pulled-back form is smooth on
the compact source and \(\overline{\mathscr T}_\Cc\) has finite mass.

Fix a source \(p\)-cell \(\sigma\), and write \(F_{\sigma,x}\) for the
affine complex fibre with phase parameter \(x\in S_{N(H_\sigma)}\).
If \(\dim A_\R(H_\sigma)<p\), the restriction of \(\Phi_A\) to this
fibre has complex rank less than \(p\).  Consequently
\(\Phi_A^*\varphi\) vanishes on the fibre, and the cell contributes zero.

Otherwise put \(\tau=A_\R(\sigma)\) and
\(G_\sigma=A_\R(H_\sigma)\).  By
Lemmas~\ref{l:smith-pushforward} and~\ref{l:finite-torus-haar},
\(\Phi_A\) maps each affine complex fibre onto the corresponding target
fibre as an unramified covering of degree
\[
D_\sigma=[G_\sigma\cap N':A(H_\sigma\cap N)].
\]
The induced map of quotient phase tori
\[
\rho_\sigma:S_{N(H_\sigma)}\longrightarrow S_{N'(G_\sigma)}
\]
is surjective, since \(A_\R\) is surjective, and hence pushes normalised
Haar measure \(\mu_\sigma\) to normalised Haar measure \(\mu_\tau\).
Since \(A_\R|_{\aff(\sigma)}\) maps \(\sigma\) bijectively onto
\(\tau\), the same degree formula holds for the truncated fibres:
\[
\int_{F_{\sigma,x}\cap\Log^{-1}(\sigma)}\Phi_A^*\varphi
=
D_\sigma
\int_{F_{\tau,\rho_\sigma(x)}\cap\Log^{-1}(\tau)}\varphi.
\]
Integrating in the phase parameter gives
\begin{align*}
&\int_{S_{N(H_\sigma)}}
\int_{F_{\sigma,x}\cap\Log^{-1}(\sigma)}
\Phi_A^*\varphi\,d\mu_\sigma(x)\\
&\qquad=
D_\sigma\int_{S_{N'(G_\sigma)}}
\int_{F_{\tau,y}\cap\Log^{-1}(\tau)}
\varphi\,d\mu_\tau(y)
=
D_\sigma\langle\mathscr T_\tau,\varphi\rangle.
\end{align*}
Thus a full-rank source cell contributes exactly
\(w_\Cc(\sigma)D_\sigma\mathscr T_\tau\), and a rank-drop cell
contributes zero.  Summing over the cells proves
\begin{equation}\label{e:local-current-push}
\left\langle j'^*(\overline\Phi_A)_*
\overline{\mathscr T}_\Cc,\varphi\right\rangle
=
\langle\mathscr T_{A_*\Cc},\varphi\rangle.
\end{equation}
The weights in this sum are precisely those of
Definition~\ref{d:tropical-pushforward}.  Since \(\varphi\) was arbitrary,
\eqref{e:tropical-current-pushforward} follows.
\end{proof}

The surjectivity hypothesis in this theorem is essential if the target is
kept equal to \(T_{N'}\).  For example, the inclusion
\[
\Z\longrightarrow\Z^2,\qquad 1\longmapsto e_1,
\]
sends \([\C^*]\) to the single fibre
\([\C^*\times\{1\}]\), whereas the tropical current of
\(\R e_1\) averages the fibres
\([\C^*\times\{\eta\}]\) over \(\eta\in S^1\).  For a non-surjective
\(A_\R\), one may instead first take the target to be the saturated image
lattice \(N'\cap A_\R(N_\R)\).

\subsection{Analytic and tropical projection formulas}
\label{ss:analytic-projection}

Combining the compatibility theorems with the projection
formula for currents of Proposition~\ref{c:analytic-projection}, we obtain a
projection formula for tropical currents, and then the tropical projection
formula independently.

\begin{corollary}[Analytic tropical projection formula]
\label{c:analytic-tropical-projection}
\label{c:tropical-current-projection}
Under the hypotheses of Theorem~\ref{t:tropical-pushforward}, let
\(\Cc'\) be a positive tropical cycle of pure codimension
\(q\leq p\) in \(N'_\R\). Then
\[
(\Phi_A)_*
\bigl(\mathscr T_\Cc\wedge\Phi_A^*\mathscr T_{\Cc'}\bigr)
=(\Phi_A)_*\mathscr T_\Cc\wedge\mathscr T_{\Cc'}.
\]
\end{corollary}

\begin{proof}
Choose compatible smooth projective toric compactifications and a
holomorphic extension \(f:X_\Sigma\to X_{\Sigma'}\) of \(\Phi_A\).
Take the target fan also compatible with \(A_*\Cc\), and refine the
source fan also to be compatible with \(D:=A^*\Cc'\),
\(\Cc+D\), and \(\Cc\cdot D\). Put
\[
\mathscr R:=\overline{\mathscr T}_\Cc,\qquad
\mathscr S:=\overline{\mathscr T}_{\Cc'},\qquad
\mathscr U:=\overline{\mathscr T}_D,\qquad
\mathscr V:=f^*\mathscr S.
\]
The first three currents have continuous superpotentials, and
\(\mathscr V\) is the positive closed graph pull-back.

We justify restriction over the open target. Put
\(W:=f^{-1}(T_{N'})\). The restriction \(f_W:W\to T_{N'}\)
is a proper holomorphic submersion: its orbits correspond to cones
\(\sigma\) with \(A_\R(\sigma)=0\), and the induced lattice maps
\(N/N_\sigma\to N'\) have full rank. The boundary
\(W\setminus T_N\) is a relative normal-crossing divisor, so the ordinary
submersion pull-back \(\mathscr V|_W=f_W^*\mathscr T_{\Cc'}\)
has no mass there. By Theorem~\ref{t:tropical-pullback}, it equals
\(\mathscr T_D\) on \(T_N\), and hence
\(\mathscr V|_W=\mathscr U|_W\).
Locality and Theorem~\ref{t:toolkit-csp-products}\textup{(b)} imply that
\((\mathscr R\wedge\mathscr V)|_W\) is the extension by zero in \(W\)
of \(\mathscr T_\Cc\wedge\Phi_A^*\mathscr T_{\Cc'}\).

The definitions of the compactified operations, followed by
Proposition~\ref{c:analytic-projection} and locality, now give
\begin{align*}
(\Phi_A)_*\bigl(\mathscr T_\Cc\wedge\Phi_A^*\mathscr T_{\Cc'}\bigr)
&=\left.f_*\bigl(\mathscr R\wedge f^*\mathscr S\bigr)\right|_{T_{N'}}\\
&=\left.\bigl((f_*\mathscr R)\wedge\mathscr S\bigr)\right|_{T_{N'}}\\
&=(\Phi_A)_*\mathscr T_\Cc\wedge\mathscr T_{\Cc'}.
\end{align*}
\end{proof}

We obtain the following analytic proof of the tropical projection formula;
compare \cite{All12}*{Theorem~3.3\textup{(d)}}.

\begin{corollary}[Tropical projection formula]
\label{c:tropical-projection}
Let \(\Cc\) and \(\Cc'\) be tropical cycles in \(N_\R\) and \(N'_\R\),
respectively, and let \(A:N\to N'\) be any lattice homomorphism. Then
\[
A_*\bigl(\Cc\cdot A^*\Cc'\bigr)=A_*\Cc\cdot\Cc'.
\]
\end{corollary}

\begin{proof}
By bilinearity it suffices to consider positive cycles: adding a
sufficiently large positive sum of the affine spans of the negative
maximal cells writes any signed cycle as a difference of positive cycles.
Put \(p:=\dim\Cc\) and \(q:=\operatorname{codim}\Cc'\).
First suppose that \(A_\R\) is surjective and \(q\leq p\leq m\).
Theorems~\ref{t:tropical-pullback}, \ref{t:tropical-pushforward}, and
\ref{t:toolkit-csp-products}\textup{(b)}, together with
Corollary~\ref{c:analytic-tropical-projection}, give
\begin{align*}
\mathscr T_{A_*(\Cc\cdot A^*\Cc')}
&=(\Phi_A)_*\bigl(\mathscr T_\Cc\wedge\Phi_A^*\mathscr T_{\Cc'}\bigr)\\
&=(\Phi_A)_*\mathscr T_\Cc\wedge\mathscr T_{\Cc'}
=\mathscr T_{A_*\Cc\,\cdot\,\Cc'}.
\end{align*}
Since tropical currents determine their cycles, the result follows in
this case.

For general \(A\), put \(H:=A_\R(N_\R)\), \(h:=\dim H\), and
\(L:=H\cap N'\). Factor \(A=i\circ B\), where \(B:N\to L\) is
surjective over \(\R\) and \(i:L\hookrightarrow N'\) is the inclusion.
Write \(E:=i^*\Cc'\), viewed intrinsically as a cycle in \(H\).
The definitions give, for every cycle \(G\) in \(N_\R\),
\[
A^*\Cc'=B^*E,\qquad A_*G=i_*B_*G,
\qquad i_*E=[H]\cdot\Cc'.
\]
We must distinguish stable intersection in \(H\) from that in \(N'_\R\).
For any cycle \(F\) in \(H\), generic displacement gives
\[
i_*\bigl(F\cdot_H i^*\Cc'\bigr)=i_*F\cdot\Cc'.
\]
Indeed, use successively smaller generic displacements of \(\Cc'\) in
\(N'_\R\) and of \(F\) inside \(H\), and pass to their stable limits.
The transverse intersections
agree setwise, and their multiplicities agree because
\[
[N':L+P]\,[L:K+(L\cap P)]=[N':K+P]
\]
whenever the indices are finite. Here \(P\) is the direction lattice of
a target cell and \(K\subseteq L\) is the direction lattice of a cell
of \(F\). This identity follows from
\((L+P)/(K+P)\simeq L/(K+(L\cap P))\).
Taking instead \(K=B(N)\) proves the pull-back identity above by the
same graph-displacement calculation. Since \(L\) is saturated, \(i_*\)
introduces no additional lattice factor.

If \(q>h\), then \(E=0\); if \(q>p\), the products have negative
expected dimension. Both sides vanish in either case. If \(p>h\),
then \(A_*\Cc=0\). Each transverse cell contributing to
\(\Cc\cdot B^*E\) has direction containing
\(H_\sigma\cap\ker B_\R\) for some \(p\)-cell \(\sigma\) of \(\Cc\).
This space has dimension at least \(p-h>0\), so its image has smaller
dimension and its push-forward also vanishes.

It remains to consider \(q\leq p\leq h\). Applying the surjective case
to \(B\), followed by the intrinsic-intersection identity, gives
\begin{align*}
A_*\bigl(\Cc\cdot A^*\Cc'\bigr)
&=i_*B_*\bigl(\Cc\cdot B^*E\bigr)\\
&=i_*\bigl(B_*\Cc\cdot_H E\bigr)\\
&=i_*B_*\Cc\cdot\Cc'
=A_*\Cc\cdot\Cc'.
\end{align*}
\end{proof}

\begin{example}[A non-surjective inclusion]
\label{ex:non-surjective}
Let \(N=\Z\), \(N'=\Z^2\) and \(A(u)=ue_1\).  Then \(A_\R\) is not
surjective and \(\Phi_A(z)=(z,1)\).  Take \(\Cc=\R\) and
\(\Cc'=\{x_1=0\}\subseteq\R^2\), both with weight one, so that
\[
\sT_\Cc=[\C^*],
\qquad
\sT_{\Cc'}=\int_{S^1}[\{\eta\}\times\C^*]\,d\mu(\eta),
\]
where \(\mu\) is the normalised Haar probability measure.  Here
\(A^*\Cc'=[\{0\}]\), and by Theorem~\ref{t:tropical-pullback} the current
\(\Phi_A^*\sT_{\Cc'}=\sT_{A^*\Cc'}\) is the measure \(\mu\) on the unit
circle of \(\C^*\).  The identity of
Corollary~\ref{c:analytic-tropical-projection} still holds, although
\(A_\R\) is not surjective:
\[
(\Phi_A)_*\bigl(\sT_\Cc\wedge\Phi_A^*\sT_{\Cc'}\bigr)
=\int_{S^1}[\{(\eta,1)\}]\,d\mu(\eta)
=(\Phi_A)_*\sT_\Cc\wedge\sT_{\Cc'},
\]
since \((\Phi_A)_*\sT_\Cc=[\C^*\times\{1\}]\) meets each fibre
\(\{\eta\}\times\C^*\) transversely in the single point \((\eta,1)\).
On the tropical side,
\[
A_*\bigl(\Cc\cdot A^*\Cc'\bigr)=[\{(0,0)\}]=A_*\Cc\cdot\Cc',
\]
as Corollary~\ref{c:tropical-projection} asserts.  However, the tropical
current of the point \((0,0)\) is the normalised Haar measure on
\(S^1\times S^1\), not on \(S^1\times\{1\}\).  Equivalently,
\((\Phi_A)_*\sT_\Cc=[\C^*\times\{1\}]\) is not the tropical current of
\(A_*\Cc=[\R e_1]\), which averages the fibres \(\C^*\times\{\eta\}\) over
\(\eta\in S^1\); compare the remark after
Theorem~\ref{t:tropical-pushforward}.  Thus the identity of currents holds,
but its two sides are not tropical currents, and it does not by itself
give the tropical projection formula.  This is why the proof of
Corollary~\ref{c:tropical-projection} passes through the factorisation
\(A=i\circ B\).  Here \(B:\Z\to L=\Z e_1\) is an isomorphism and
\(i:L\hookrightarrow\Z^2\) is the inclusion, which is treated tropically.
\end{example}

\subsection{Alternative proofs for the projection formulas}
\label{ss:alternative-proofs}

This subsection gives an alternative proof of the compatibility formulas
proved in Subsections~\ref{ss:tropical-current-pullback} and
\ref{ss:tropical-current-pushforward}.  It uses the tropical operations of
Subsections~\ref{ss:tropical-pushforward} and
\ref{ss:tropical-graph-pullback}, together with the compactified graph
construction of Subsection~\ref{ss:compactified-graph-operations}.

\begin{theorem}[Alternative monomial compatibility]
\label{t:alternative-monomial-compatibility}
Assume that \(A_\R:N_\R\to N'_\R\) is surjective.  Let \(\Cc\) be a
positive tropical cycle of pure dimension \(p\leq m\) in \(N_\R\), and
let \(\Cc'\) be a positive tropical cycle of pure codimension \(q\leq m\)
in \(N'_\R\).  Then
\[
\Phi_A^*\mathscr T_{\Cc'}=\mathscr T_{A^*\Cc'},
\qquad
(\Phi_A)_*\mathscr T_\Cc=\mathscr T_{A_*\Cc}.
\]
Thus this is an alternative proof of Theorem~\ref{t:tropical-pushforward}
and of the surjective case of Theorem~\ref{t:tropical-pullback}.
\end{theorem}

Surjectivity is used in this proof to lift target translations to source
translations and to ensure that inverse images have the expected
codimension.  The general, possibly non-surjective, pull-back remains
covered by Theorem~\ref{t:tropical-pullback}.

\begin{proof}
We prove the theorem in four steps.

\smallskip
\noindent\emph{Step 1.}
By \cite{AHR16}*{Theorem~5.4}, there are fan cycles \(F_i\) in \(N_\R\),
fan cycles \(F'_j\) in \(N'_\R\), and vectors \(v_i\in N_\R\) and
\(v'_j\in N'_\R\) such that
\begin{equation}\label{e:translated-fan-decomposition}
\Cc=\sum_i(F_i+v_i),
\qquad
\Cc'=\sum_j(F'_j+v'_j).
\end{equation}
These are equalities in the groups of tropical cycles, not merely rational
equivalences.  In particular, the fan cycles in the sums may have signed
weights.  The proof of the cited theorem makes the decomposition by
choosing a point in a component of the locus of minimum splitting
dimension and subtracting the translated star fan
\[
\operatorname{Star}_{\Cc}(v)+v.
\]
This removes that component.  After finitely many repetitions the minimum
splitting dimension increases, and induction gives
\eqref{e:translated-fan-decomposition}.

Here is why translations cause no difficulty.  Given \(v\in N_\R\),
choose \(a_v\in T_N\) with \(\Log(a_v)=v\), and let
\[
t_v:T_N\longrightarrow T_N,
\qquad
t_v(z)=a_vz.
\]
The choice of \(a_v\) is immaterial for tropical currents, since two
choices differ by an element of \(S_N\).  If
\(t'_{A_\R v}\) denotes multiplication by \(\Phi_A(a_v)\) on \(T_{N'}\),
then
\begin{equation}\label{e:translation-equivariance}
\Log\circ t_v=\Log+v,
\qquad
\Phi_A\circ t_v=t'_{A_\R v}\circ\Phi_A,
\qquad
\mathscr T_{F+v}=(t_v)_*\mathscr T_F.
\end{equation}
It follows that
\begin{equation}\label{e:translation-pushforward}
(\Phi_A)_*\mathscr T_{F+v}
=
(t'_{A_\R v})_*(\Phi_A)_*\mathscr T_F,
\qquad
A_*(F+v)=A_*F+A_\R v.
\end{equation}
Here, and below, adding a vector to a cycle means translating the cycle by
that vector.
For a target translation \(v'\in N'_\R\), choose \(v\in N_\R\) with
\(A_\R v=v'\), which is possible by surjectivity.  The same commutative
square gives
\begin{equation}\label{e:translation-pullback}
\Phi_A^*\mathscr T_{F'+v'}
=
(t_v)_*\Phi_A^*\mathscr T_{F'},
\qquad
A^*(F'+v')=A^*F'+v.
\end{equation}
The last cycle is independent of the chosen lift of \(v'\), because
\(\ker A_\R\) is contained in the lineality space of \(A^*F'\).

Both current operations are linear on the signed currents occurring in
\eqref{e:translated-fan-decomposition}. Indeed, push-forward is a proper
direct image on the compactifications, while pull-back on the open tori is
the ordinary pull-back by the submersion \(\Phi_A\), by
Lemma~\ref{l:graph-restriction}.

For a signed fan cycle \(G\) of pure dimension \(d\), we use the decomposition
\[
G=(G+\lambda B)-\lambda B.
\]
To construct \(B\), for each maximal cone
\(\sigma\) with negative weight, take the weight-one fan supported on the
rational linear space \(H_\sigma\), and let \(B\) be their sum. After a
common subdivision, \(B\) has positive weight on every negative cone of
\(G\). Hence, for a sufficiently large positive integer \(\lambda\), both
\(G+\lambda B\) and \(\lambda B\) are positive balanced fan cycles.
Linearity of the current operations and of tropical push-forward and
pull-back therefore reduces both assertions to a positive
\(p\)-dimensional fan \(F\subseteq N_\R\) and a positive
codimension-\(q\) fan \(F'\subseteq N'_\R\).

\smallskip
\noindent\emph{Step 2.}
Choose smooth projective toric compactifications compatible with the fan
cycles and with \(A\), as in
Subsection~\ref{ss:compactified-graph-operations}, and take subdivisions
so that the images of cones form a fan.  We first compute the coefficients
over the relative interiors of the maximal cones.

Let \(\sigma\) be a \(p\)-dimensional cone of \(F\) on which
\(A_\R|_{H_\sigma}\) is injective, and put
\[
\tau=A_\R(\sigma),
\qquad
d_\sigma=[N'_\tau:A(N_\sigma)].
\]
On every analytic fibre over \(\sigma^\circ\), the monomial map is a finite
unramified map onto the corresponding fibre over \(\tau^\circ\), of degree
\(d_\sigma\).  Fulton--Sturmfels compute this same toric degree in
\cite{FS97}*{(2.6)--(2.7)}.  The induced map between the normal
phase tori carries normalised Haar measure to normalised Haar measure.
Consequently, after summing all source cones mapping onto \(\tau\), the
coefficient of the push-forward current over \(\Log^{-1}(\tau^\circ)\) is
\begin{equation}\label{e:alternative-push-weight}
\sum_{\substack{\sigma\in F,\ \dim\sigma=p\\
                 A_\R(\sigma)=\tau}}
w_F(\sigma)[N'_\tau:A(N_\sigma)]
=w_{A_*F}(\tau).
\end{equation}
This accounts for all mass over \(\Log^{-1}(\tau^\circ)\).  Indeed, if a
sequence in a full-rank cone \(\sigma\) approached the source toric
boundary while its image stayed in a compact subset of the open target,
its unbounded logarithmic directions would contain a nonzero vector
\[
u\in H_\sigma\cap\ker A_\R.
\]
This contradicts the injectivity of \(A_\R|_{H_\sigma}\).  Hence no
boundary contribution is hidden in
\eqref{e:alternative-push-weight}.
Thus Fulton--Sturmfels' toric degree is precisely the coefficient in
Definition~\ref{d:tropical-pushforward}.

For pull-back, let \(\kappa\) be a codimension-\(q\) cone of the
source fan, and let \(\tau\) be the smallest cone of the target fan
containing \(A_\R(\kappa)\). Surjectivity gives
\(\operatorname{codim}\tau\leq q\). By
\cite{FS97}*{Proposition~2.7}, its pull-back coefficient is zero if \(\operatorname{codim}\tau<q\).
We set \(w_{F'}(\tau)=0\) outside the support of \(F'\).
Suppose now that \(\operatorname{codim}\tau=q\), and put
\[
K_\tau:=A_\R^{-1}(H_\tau).
\]
Surjectivity of \(A_\R\) gives \(\operatorname{codim}K_\tau=q\).
Since \(\kappa\subseteq K_\tau\) has the same dimension,
\[
H_\kappa=K_\tau,
\qquad
N_\kappa=K_\tau\cap N.
\]
The induced map of normal lattices is
\[
\overline A_\tau:N/N_\kappa\longrightarrow N'/N'_\tau.
\]
It is injective with finite cokernel, of order
\([N':A(N)+N'_\tau]\). The lattice of the graph is
\[
N_{\Gamma_A}:=\{(u,A(u)):u\in N\}\subseteq N\oplus N'.
\]
The graph-intersection index is
\begin{align}
&[N\oplus N':
  N_{\Gamma_A}+(N\oplus N'_\tau)]
\notag\\
&\hspace{35mm}=[N':A(N)+N'_\tau].
\label{e:alternative-graph-index}
\end{align}
Indeed, modulo \(N\oplus N'_\tau\), the graph lattice maps onto the image
of \(A(N)\) in \(N'/N'_\tau\). The first projection is an integral
isomorphism from the graph to \(N\), so it contributes no further index.
Fulton--Sturmfels' dominant pull-back formula
\cite{FS97}*{Proposition~2.7}, equivalently the graph formula
\cite{FS97}*{Corollary~3.7}, therefore shows that the
coefficient of the pull-back current over \(\Log^{-1}(\kappa^\circ)\) is
\begin{equation}\label{e:alternative-pull-weight}
w_{F'}(\tau)[N':A(N)+N'_\tau]
=w_{A^*F'}(\kappa).
\end{equation}
Fibrewise, this is the degree of the finite covering of normal phase tori
induced by \(\overline A_\tau\). Pulling back the Haar family counts its
sheets and gives the same factor. Hence
\eqref{e:alternative-push-weight} and
\eqref{e:alternative-pull-weight} compute all top-dimensional
coefficients of the push-forward \((\Phi_A)_*\mathscr T_F\) and the
pull-back \(\Phi_A^*\mathscr T_{F'}\).

\smallskip
\noindent\emph{Step 3.}
We now check that there are no other kinds of current in the graph
operations.  First suppose that \(F\) and \(F'\) are positive, and put
\[
P_{F'}:=\Phi_A^*\mathscr T_{F'},
\qquad
Q_F:=(\Phi_A)_*\mathscr T_F.
\]
They are positive closed currents by the compactified graph construction.
Since \(\Phi_A\) is a submersion, its pull-back is locally the pull-back by
a coordinate projection.  It follows that
\begin{equation}\label{e:alternative-pull-support}
\supp P_{F'}
=
\Phi_A^{-1}(\supp\mathscr T_{F'})
=
\Log^{-1}\bigl(A_\R^{-1}(|F'|)\bigr).
\end{equation}
The complex \(A_\R^{-1}(F')\) is pure of codimension \(q\), again by
surjectivity of \(A_\R\).

For push-forward, let \(\Delta_F\) be the image fan obtained after the
subdivision used in Step~2, and put
\begin{align*}
|D_F|
&:=
\bigcup_{\substack{\tau\in\Delta_F\\ \dim\tau=p}}\tau,
&
Z_F
&:=
\bigcup_{\substack{\tau\in\Delta_F\\ \dim\tau<p}}\tau.
\end{align*}
Thus \(Z_F\) is the lower-dimensional skeleton of the image fan and, in
particular, contains the image of every maximal cone on which the rank is
less than \(p\).
The logarithmic identity \(\Log\circ\Phi_A=A_\R\circ\Log\) gives
\begin{equation}\label{e:alternative-push-support}
\supp Q_F
\subseteq
\Log^{-1}(|D_F|\cup Z_F).
\end{equation}
Here \(Z_F\) has real dimension less than \(p\).  More precisely, the local
calculation in Step~2 shows that the closed normal current
\[
R_F:=Q_F-\mathscr T_{A_*F}
\]
is supported in \(\Log^{-1}(Z_F)\).  This set is stratified by smooth CR
manifolds of CR dimension less than \(p\).  By Demailly's first support
theorem \cite{Dem12}*{Chapter~III, Theorem~2.10}, applied successively to
the strata, \(R_F=0\).  Thus contracted cones contribute no current.
Positivity and the nonzero coefficients in
\eqref{e:alternative-push-weight} also show that the support is exactly
\(\Log^{-1}(|D_F|)\), after cones of zero total weight are omitted.

The second property is compact-torus invariance.  Let
\(r_s(z)=sz\) for \(s\in S_N\), and use the same notation in the target.
The equivariance identity
\[
\Phi_A\circ r_s=r_{\rho_A(s)}\circ\Phi_A
\]
and the \(S_{N'}\)-invariance of \(\mathscr T_{F'}\) give
\begin{equation}\label{e:alternative-pull-invariance}
(r_s)_*P_{F'}=P_{F'}
\qquad(s\in S_N).
\end{equation}
Likewise, \(A_\R\) surjective implies that
\(\rho_A:S_N\to S_{N'}\) is surjective.  Given \(s'\in S_{N'}\), choose
\(s\in S_N\) with \(\rho_A(s)=s'\).  Then
\begin{equation}\label{e:alternative-push-invariance}
(r_{s'})_*Q_F
=
(\Phi_A)_*(r_s)_*\mathscr T_F
=Q_F.
\end{equation}

The support and phase-invariance properties proved above satisfy the
hypotheses of Proposition~\ref{p:toolkit-phase-criterion}. Thus each current
is a finite positive real linear combination of tropical currents.
Collecting their cell coefficients gives balanced real-weighted fans
\(D'\) and \(D\) such that
\begin{equation}\label{e:alternative-unknown-fans}
P_{F'}=\mathscr T_{D'},
\qquad
Q_F=\mathscr T_D.
\end{equation}
The local coefficients computed in Step~2 are integers, so these fans are
integer-weighted tropical cycles, and
\begin{equation}\label{e:alternative-known-fans}
D'=A^*F',
\qquad
D=A_*F.
\end{equation}
The reduction in Step~1 and linearity give the same identities for the
signed fan summands in \eqref{e:translated-fan-decomposition}.

\smallskip
\noindent\emph{Step 4.}
The class identity \eqref{e:fan-current-class} gives a global
cohomological interpretation of the local calculation. Under the
Minkowski-weight isomorphism \cite{FS97}*{Theorem~2.1}, proper toric
push-forward and toric graph pull-back transform the weights by
\begin{equation}\label{e:cohomological-weight-transformations}
F\longmapsto A_*F,
\qquad
F'\longmapsto A^*F',
\end{equation}
with exactly the indices in
\eqref{e:alternative-push-weight} and
\eqref{e:alternative-pull-weight}.  Thus
\eqref{e:fan-current-class} and
\eqref{e:cohomological-weight-transformations} are the cohomological
form of \eqref{e:alternative-known-fans}.

This class calculation is a global interpretation of the local
calculation, rather than a replacement for it.  A current supported on the
toric boundary disappears after restriction to the open torus but can
change the compactified cohomology class.  The local calculation in
Step~2 and the support argument in Step~3 remove
that possible ambiguity.

For translated fans, \eqref{e:fan-current-class} gives
\(\{\overline{\mathscr T}_{F+v}\}=F\), so the class forgets the translation.
This is why Step~1 also needs the explicit translation argument.

Finally, apply \eqref{e:alternative-known-fans},
\eqref{e:translation-pushforward}, and
\eqref{e:translation-pullback} term by term in
\eqref{e:translated-fan-decomposition}.  Linearity gives
\begin{align*}
(\Phi_A)_*\mathscr T_\Cc
&=
\sum_i\mathscr T_{A_*(F_i+v_i)}
=\mathscr T_{A_*\Cc},\\
\Phi_A^*\mathscr T_{\Cc'}
&=
\sum_j\mathscr T_{A^*(F'_j+v'_j)}
=\mathscr T_{A^*\Cc'},
\end{align*}
which proves both assertions.
\end{proof}

%%%%%%%%%%%%%%%%%%%%%%%%%%
\appendix
\section{Tropical Current Toolkit}\label{s:toolkit}

We recall the construction and the results needed in
Sections~\ref{s:tropical} and~\ref{s:projection},
using the conventions of \cites{BH17,BD}.
For the definitions in coordinates, see the first author's thesis
\cite{Babaee}*{\S3.1}.

\begin{definition}[Tropical cycles]
\label{d:toolkit-tropical-variety}
Let \(N\) be a lattice of rank \(n\), and set
\(N_\R:=\R\otimes_\Z N\) and \(M:=\operatorname{Hom}(N,\Z)\).
A polyhedron in \(N_\R\) is rational if it is cut out by finitely many
inequalities \(\langle m,x\rangle\geq a\), with \(m\in M\) and
\(a\in\R\). Let \(\cC\) be a finite pure \(p\)-dimensional rational
polyhedral complex, with integer weights \(w_\cC(\sigma)\) on its
maximal cells. For each cell \(\sigma\), put
\[
H_\sigma:=\operatorname{span}_\R(\sigma-\sigma),\qquad
N_\sigma:=H_\sigma\cap N.
\]
For a codimension-one face \(\tau\) of \(\sigma\), let
\(u_{\sigma/\tau}\in N_\sigma/N_\tau\) be the primitive generator
pointing from \(\tau\) into \(\sigma\). The complex is \emph{balanced}
if
\[
\sum_{\substack{\sigma\supset\tau\\\dim\sigma=p}}
w_\cC(\sigma)u_{\sigma/\tau}=0
\qquad\text{in }N/N_\tau
\]
for every \((p-1)\)-dimensional cell \(\tau\); for \(p=0\), this
condition is trivial.

A balanced complex will be called a \emph{tropical cycle}, and a tropical cycle with only positive integer weights will be called
\emph{positively weighted}, or simply \emph{positive}. We identify tropical cycles under subdivisions with inherited weights, ignoring faces with weight equal to zero. The support
\(|\cC|\) is the union of its maximal cells with nonzero weights.
\end{definition}

\begin{definition}[Tropical currents]\label{d:toolkit-tropical-current}
With the lattice notation above, put
\[
T_N:=\C^*\otimes_\Z N,\qquad S_N:=S^1\otimes_\Z N.
\]
Write \(\Log=(-\log|\cdot|)\otimes1\) and
\(\Arg=(z\mapsto z/|z|)\otimes1\). For a rational polyhedron \(\sigma\),
put \(N(\sigma):=N/N_\sigma\).
The phase map
\(\pi_{\aff(\sigma)}:\Log^{-1}(\aff(\sigma))\to S_{N(\sigma)}\)
is induced by \(\Arg\); its full fibres are translates of \(T_{N_\sigma}\).
For a finite pure \(p\)-dimensional weighted rational complex \(\cC\), set
\begin{align}
\sT_\sigma
&:=\mathbf1_{\Log^{-1}(\sigma)}
\int_{S_{N(\sigma)}}[\pi_{\aff(\sigma)}^{-1}(x)]\,d\mu_\sigma(x),\notag\\
\sT_\cC
&:=\sum_{\substack{\sigma\in\cC\\\dim\sigma=p}}
w_\cC(\sigma)\sT_\sigma,
\label{e:tropical-current-decomposition}
\end{align}
where \(\mu_\sigma\) is normalised Haar probability measure.
This current has bidimension \((p,p)\), is \(S_N\)-invariant and unchanged
by subdivision. It is closed precisely when \(\cC\) is balanced;
nonnegative weights give a positive current
\cite{BH17}*{Definition~2.7 and Theorem~2.9}.
We also write \(N(H):=N/(H\cap N)\) for a rational subspace \(H\),
with the analogous notation for other lattices.
\end{definition}

\begin{proposition}[Compatible compactifications]
\label{p:toolkit-compatible-models}
For a polyhedron \(\sigma\), put
\(\operatorname{rec}(\sigma):=
\{v:\sigma+\R_{\geq0}v\subseteq\sigma\}\).
A complex \(\cC\) is \emph{compatible} with a fan \(\Sigma\) if
\(\operatorname{rec}(\sigma)\in\Sigma\) for every cell \(\sigma\).
After subdivision, any finite collection of tropical cycles admits a common
compatible smooth projective fan, refining any prescribed projective fan
\cite{BD}*{Proposition~5.3}.

Let \(\cC\) be a positive tropical cycle of dimension \(p\), compatible with such a fan.
Its extension by zero \(\overline{\sT}_\cC\) to \(X_\Sigma\) is positive
closed, with no mass on the toric boundary \cite{BH17}*{Proposition~4.4}.
For each cell \(\sigma\),
\[
\overline{\Log^{-1}(\sigma)}^{\,X_\Sigma}
\subseteq U_{\operatorname{rec}(\sigma)}.
\]
In this chart the affine-fibre closures are smooth and transverse to the
invariant boundary divisors \cite{BH17}*{Lemmas~4.8 and~4.10}.
Under the identification of toric cohomology with Minkowski weights,
\begin{equation}\label{e:fan-current-class}
\{\overline{\sT}_\cC\}=\operatorname{rec}(\cC);
\qquad
\{\overline{\sT}_F\}=F\quad\text{for a compatible fan cycle }F
\end{equation}
\cite{BH17}*{Theorem~4.7}.
Here the recession cycle sums the weights of the \(p\)-cells having the
same \(p\)-dimensional recession cone.
The class identities extend by linearity to signed cycles.
\end{proposition}

\begin{definition}[Stable intersection]
\label{d:stable-intersection}
Consider tropical cycles \(\cC_1,\cC_2\subseteq N_\R\), with \(\cC_i\)
purely \(p_i\)-dimensional, and set \(p:=p_1+p_2-n\).  When \(p\) is
negative, we put \(\cC_1\cdot\cC_2:=0\).  For \(p\geq0\), we
refine both complexes until the sets \(\sigma_1\cap\sigma_2\), with
\(\sigma_i\in\cC_i\), are the cells of a polyhedral complex, called the
intersection complex.  Given a cell \(\tau\) of \(\cC_i\), let
\(\operatorname{Star}_{\cC_i}(\tau)\) denote the weighted fan formed by the
cones \(\{\lambda(x-y):\lambda\geq0,\ x\in\sigma,\ y\in\tau\}\), one for
each cell \(\sigma\) of \(\cC_i\) containing \(\tau\); a maximal cone
inherits the weight of its cell.
\begin{enumerate}[label=\textup{(\alph*)}]
\item\label{i:stable-transverse}
\emph{Transversality.}  The cycles intersect \emph{transversely} when
\(|\cC_1|\cap|\cC_2|\) is empty or purely \(p\)-dimensional and, for
each of its \(p\)-dimensional cells \(\tau\), one can find maximal cells
\(\sigma_1\in\cC_1\) and \(\sigma_2\in\cC_2\) with
\(\tau\subseteq\sigma_1\cap\sigma_2\) and
\[
\operatorname{relint}\tau\cap\operatorname{relint}\sigma_1
\cap\operatorname{relint}\sigma_2\neq\varnothing,
\qquad
H_{\sigma_1}+H_{\sigma_2}=N_\R.
\]
Then \(\cC_1\cdot\cC_2\) is the cycle on \(|\cC_1|\cap|\cC_2|\) giving
\(\tau\) the multiplicity
\begin{equation}\label{e:stable-transverse}
w_{\cC_1\cdot\cC_2}(\tau)
=
w_{\cC_1}(\sigma_1)\,w_{\cC_2}(\sigma_2)\,[N:N_{\sigma_1}+N_{\sigma_2}].
\end{equation}
\item\label{i:stable-general}
\emph{Arbitrary position.}  Choose \(v\in N_\R\) generic, meaning that
\(v\) avoids finitely many proper linear subspaces, which depend only on
the cells of \(\cC_1\) and \(\cC_2\).  To a \(p\)-dimensional cell
\(\tau\) of the intersection complex we attach the multiplicity
\begin{equation}\label{e:stable-general}
w_{\cC_1\cdot\cC_2}(\tau)
=
\sum_{\sigma_1,\sigma_2}
w_{\cC_1}(\sigma_1)\,w_{\cC_2}(\sigma_2)\,[N:N_{\sigma_1}+N_{\sigma_2}],
\end{equation}
summing over the pairs \((\sigma_1,\sigma_2)\) of top-dimensional cones,
\(\sigma_i\) in \(\operatorname{Star}_{\cC_i}(\tau)\), for which
\(\sigma_1\cap(\sigma_2+v)\neq\varnothing\); cells with vanishing
multiplicity are removed.  Alternatively, \(\cC_1\) and
\(\cC_2+\epsilon v\) intersect transversely once \(\epsilon>0\) is small
enough, and \(\cC_1\cdot\cC_2\) arises from \(\cC_1\cdot(\cC_2+\epsilon v)\)
by letting \(\epsilon\) tend to \(0\) and adding up the multiplicities of
all cells with a common limit cell.
\end{enumerate}
The multiplicities \eqref{e:stable-general} do not depend on which
generic \(v\) is used.  The resulting balanced complex \(\cC_1\cdot\cC_2\) has
pure dimension \(p\), has positive weights whenever \(\cC_1\) and
\(\cC_2\) do, and agrees with \eqref{e:stable-transverse} under the
hypothesis of \textup{(a)}; see \cite{Mik06} and \cite{MS15}*{\S3.6}.
\end{definition}

\begin{theorem}[Continuous superpotentials and intersections]
\label{t:toolkit-csp-products}
Let \(\cC\) be a positive tropical cycle compatible with a smooth projective
fan \(\Sigma\). Its extension \(\overline{\sT}_\cC\) to \(X_\Sigma\)
has a continuous superpotential \cite{BD}*{Theorem~5.7}.
The following consequences will be used:
\begin{enumerate}[label=\textup{(\alph*)}]
\item\label{i:toolkit-continuity}
On a compact K\"ahler manifold \(X\), a fixed positive closed current \(\sR\)
with a continuous superpotential can be wedged with any positive closed
current \(\sS\) of suitable bidegree. For positive closed currents
\(\sS_j\to\sS\) weakly, with bounded masses,
\[
\sR\wedge\sS_j\lto\sR\wedge\sS.
\]
These products are local. Moreover, \(\sR\) admits smooth real closed
SP-uniform approximations, meaning that the normalised superpotentials
converge uniformly on \(*\)-bounded sets; the approximants need not be
positive \cite{DS10}*{Proposition~3.2.8 and Theorem~3.3.2},
\cite{BD}*{Proposition~2.6 and Lemma~2.7}.
\item\label{i:toolkit-stable-intersection}
If \(\cC,\mathcal D\) are positive tropical cycles whose codimensions sum
to at most \(n\), and \(\Sigma\) is smooth projective and compatible with
\(\cC+\mathcal D\), then
\[
\overline{\sT}_\cC\wedge\overline{\sT}_{\mathcal D}
=\overline{\sT_\cC\wedge\sT_{\mathcal D}}
=\overline{\sT}_{\cC\cdot\mathcal D}.
\]
Here \(\cdot\) denotes the stable intersection of
Definition~\ref{d:stable-intersection}. In particular, the
product has no boundary mass, and its restriction to \(T_N\) is independent
of the compatible compactification
\cite{BD}*{Propositions~5.9--5.10 and Theorem~5.13}.
\end{enumerate}
\end{theorem}

\begin{remark}[Signed currents and tropical cycles]
\label{r:toolkit-signed-cycles}
With a fixed normalisation, superpotentials depend linearly on the
current. Hence a difference of currents with continuous superpotentials
has the same property. Part~\textup{(a)} of
Theorem~\ref{t:toolkit-csp-products}, including locality and SP-uniform
smooth approximation, extends to currents in the real span of positive
closed currents. Continuity is understood in the \(*\)-topology: weak
convergence with uniformly bounded masses of positive closed
decompositions \cite{DS10}*{Proposition~3.2.8 and Theorem~3.3.2}.

For signed tropical cycles, choose decompositions
\(\cC=\cC^+-\cC^-\) and
\(\mathcal D=\mathcal D^+-\mathcal D^-\) into positive balanced
tropical cycles, and a common smooth projective fan compatible with all
four summands, refining the original fan if necessary. On this model,
the signed zero extensions have continuous superpotentials, and the
identity in part~\textup{(b)} extends by bilinearity
\cite{BD}*{Remark~5.15}. The resulting products need not be positive,
and cancellations can prevent Hausdorff convergence of supports.
\end{remark}

\begin{theorem}[Dynamical tropicalisation]
\label{t:toolkit-dynamical-tropicalisation}
Let \(Z\subseteq T_N\) be an irreducible algebraic subvariety of dimension
\(p\), and let \(\Phi_m(z)=z^m\). Then
\[
m^{-(n-p)}\Phi_m^*[Z]
\lto\sT_{\operatorname{Trop}_0(Z)}\quad\text{on }T_N,
\]
where \(\operatorname{Trop}_0\) uses the trivial valuation and its tropical
multiplicities \cite{DynTrop}*{Theorem~A}.
If \(X_\Sigma\) is smooth projective and compatible with
\(\operatorname{Trop}_0(Z)\), the power maps extend to \(X_\Sigma\) and
\[
m^{-(n-p)}\Phi_m^*[\overline Z]
\lto\overline{\sT}_{\operatorname{Trop}_0(Z)}
\quad\text{on }X_\Sigma
\]
\cite{BD}*{Theorem~7.6}.
\end{theorem}

\begin{proposition}[Phase-invariance criterion]
\label{p:toolkit-phase-criterion}
Let \(\sT\) be a positive closed \(S_N\)-invariant current of bidimension
\((p,p)\) whose support is \(\Log^{-1}(|P|)\), for a finite pure
\(p\)-dimensional rational polyhedral complex \(P\).
Then \(\sT\) is a finite positive real linear combination of tropical
currents associated with positive integer-weighted cycles on subcomplexes
of \(P\). In particular, \(P\) admits positive integer weights making it
balanced \cite{DynTrop}*{Proposition~4.6}.
\end{proposition}
The integer-weighted formulation follows because the cone of nonnegative
solutions of the integer balancing equations is rational polyhedral.

\section*{Use of generative AI tools}

Frontier LLMs were used only under the authors' direction, for drafting
parts of the exposition, and for revising some proofs and examples; they did not originate any of the theorems or
their proofs.  The authors
have checked all mathematical content and take full responsibility for
the entire content of the article.

\bibliographystyle{amsrn}
\bibliography{main}

\begin{bibdiv}
\begin{biblist}

\bib{All12}{article}{
      author={Allermann, Lars},
       title={Tropical intersection products on smooth varieties},
        date={2012},
     journal={J. Eur. Math. Soc.},
      volume={14},
      number={1},
       pages={107\ndash 126},
}

\bib{AHR16}{article}{
      author={Allermann, Lars},
      author={Hampe, Simon},
      author={Rau, Johannes},
       title={On rational equivalence in tropical geometry},
        date={2016},
     journal={Canad. J. Math.},
      volume={68},
      number={2},
       pages={241\ndash 257},
}

\bib{AllRau10}{article}{
      author={Allermann, Lars},
      author={Rau, Johannes},
       title={First steps in tropical intersection theory},
        date={2010},
        ISSN={0025-5874},
     journal={Math. Z.},
      volume={264},
      number={3},
       pages={633\ndash 670},
         url={https://doi.org/10.1007/s00209-009-0483-1},
      review={\MR{2591823}},
}

\bib{Babaee}{thesis}{
      author={Babaee, Farhad},
       title={Complex tropical currents},
        type={Ph.D. Thesis},
organization={Universit\'{e} de Bordeaux and Universit\`{a} degli Studi di Padova (cotutelle)},
        date={2014},
         url={https://theses.fr/2014BORD0071},
        note={NNT: 2014BORD0071},
}

\bib{DynTrop}{article}{
      author={Babaee, Farhad},
       title={Dynamical tropicalisation},
        date={2023},
        ISSN={1050-6926,1559-002X},
     journal={J. Geom. Anal.},
      volume={33},
      number={3},
       pages={Paper No. 74, 38},
         url={https://doi.org/10.1007/s12220-022-01105-9},
      review={\MR{4531051}},
}

\bib{BD}{unpublished}{
      author={Babaee, Farhad},
      author={Dinh, Tien-Cuong},
       title={Continuity of the superpotentials and slices of tropical currents},
        date={2025},
         url={https://arxiv.org/abs/2506.09828v1},
        note={Preprint, arXiv:2506.09828v1 [math.AG]},
}

\bib{BH17}{article}{
      author={Babaee, Farhad},
      author={Huh, June},
       title={A tropical approach to a generalized {H}odge conjecture for positive currents},
        date={2017},
        ISSN={0012-7094},
     journal={Duke Math. J.},
      volume={166},
      number={14},
       pages={2749\ndash 2813},
         url={https://doi.org/10.1215/00127094-2017-0017},
      review={\MR{3707289}},
}

\bib{BGJK21}{article}{
      author={Burgos~Gil, Jos\'{e}~Ignacio},
      author={Gubler, Walter},
      author={Jell, Philipp},
      author={K\"{u}nnemann, Klaus},
       title={A comparison of positivity in complex and tropical toric geometry},
        date={2021},
     journal={Math. Z.},
      volume={299},
       pages={1199\ndash 1255},
         url={https://doi.org/10.1007/s00209-021-02697-8},
}

\bib{Cai23}{unpublished}{
      author={Cai, Yulin},
       title={The push-forwards and pull-backs of {$\delta$}-forms and applications to non-archimedean {A}rakelov geometry},
        date={2023},
         url={https://arxiv.org/abs/2303.04978},
        note={Preprint, arXiv:2303.04978},
}

\bib{CLD23}{unpublished}{
      author={Chambert-Loir, Antoine},
      author={Ducros, Antoine},
       title={Formes diff\'{e}rentielles r\'{e}elles et courants sur les espaces de {B}erkovich},
        date={2025},
         url={https://arxiv.org/abs/1204.6277v2},
        note={Unpublished manuscript, arXiv:1204.6277v2, 25 July 2025, 608 pp.},
}

\bib{CDTMNRS26}{article}{
      author={Clarke, Oliver},
      author={Dewar, Sean},
      author={Green-Tripp, Daniel},
      author={Maxwell, James},
      author={Nixon, Anthony},
      author={Ren, Yue},
      author={Smith, Ben},
       title={A tropical approach to rigidity: counting realisations of frameworks},
        date={2026},
     journal={J. London Math. Soc.},
      volume={113},
      number={2},
       pages={Paper No. e70438},
         url={https://doi.org/10.1112/jlms.70438},
        note={arXiv:2502.10255},
}

\bib{CLS11}{book}{
      author={Cox, David~A.},
      author={Little, John~B.},
      author={Schenck, Henry~K.},
       title={Toric varieties},
      series={Graduate Studies in Mathematics},
   publisher={American Mathematical Society, Providence, RI},
        date={2011},
      volume={124},
        ISBN={978-0-8218-4819-7},
         url={https://doi.org/10.1090/gsm/124},
      review={\MR{2810322}},
}

\bib{DTDK25}{unpublished}{
      author={de~Th\'{e}lin, Henry},
      author={Dinh, Tien-Cuong},
      author={Kaufmann, Lucas},
       title={Exponential equidistribution of periodic points for endomorphisms of {$\mathbb{P}^k$}},
        date={2025},
        note={Preprint},
}

\bib{Dem82}{article}{
      author={Demailly, Jean-Pierre},
       title={Sur les nombres de {L}elong associ\'es \`a l'image directe d'un courant positif ferm\'e},
        date={1982},
     journal={Ann. Inst. Fourier (Grenoble)},
      volume={32},
      number={2},
       pages={37\ndash 66},
}

\bib{Dem92}{article}{
      author={Demailly, Jean-Pierre},
       title={Regularization of closed positive currents and intersection theory},
        date={1992},
     journal={J. Algebraic Geom.},
      volume={1},
      number={3},
       pages={361\ndash 409},
}

\bib{Dem12}{book}{
      author={Demailly, Jean-Pierre},
       title={Complex analytic and differential geometry},
        date={2012},
        note={Available at \url{https://www-fourier.univ-grenoble-alpes.fr/~demailly/manuscripts/agbook.pdf}},
}

\bib{DNV18}{article}{
      author={Dinh, Tien-Cuong},
      author={Nguy\^{e}n, Vi\^{e}t-Anh},
      author={Vu, Duc-Viet},
       title={Super-potentials, densities of currents and number of periodic points for holomorphic maps},
        date={2018},
        ISSN={0001-8708},
     journal={Adv. Math.},
      volume={331},
       pages={874\ndash 907},
         url={https://doi.org/10.1016/j.aim.2018.04.005},
      review={\MR{3804691}},
}

\bib{DS04}{article}{
      author={Dinh, Tien-Cuong},
      author={Sibony, Nessim},
       title={Regularization of currents and entropy},
        date={2004},
        ISSN={0012-9593},
     journal={Ann. Sci. \'Ecole Norm. Sup. (4)},
      volume={37},
      number={6},
       pages={959\ndash 971},
         url={https://doi.org/10.1016/j.ansens.2004.09.002},
      review={\MR{2119243}},
}

\bib{DS07}{article}{
      author={Dinh, Tien-Cuong},
      author={Sibony, Nessim},
       title={Pull-back of currents by holomorphic maps},
        date={2007},
        ISSN={0025-2611},
     journal={Manuscripta Math.},
      volume={123},
      number={3},
       pages={357\ndash 371},
         url={https://doi.org/10.1007/s00229-007-0103-5},
      review={\MR{2314090}},
}

\bib{DS09}{article}{
      author={Dinh, Tien-Cuong},
      author={Sibony, Nessim},
       title={Super-potentials of positive closed currents, intersection theory and dynamics},
        date={2009},
        ISSN={0001-5962},
     journal={Acta Math.},
      volume={203},
      number={1},
       pages={1\ndash 82},
         url={https://doi.org/10.1007/s11511-009-0038-7},
      review={\MR{2545825}},
}

\bib{DS10}{article}{
      author={Dinh, Tien-Cuong},
      author={Sibony, Nessim},
       title={Super-potentials for currents on compact {K}\"{a}hler manifolds and dynamics of automorphisms},
        date={2010},
        ISSN={1056-3911,1534-7486},
     journal={J. Algebraic Geom.},
      volume={19},
      number={3},
       pages={473\ndash 529},
         url={https://doi.org/10.1090/S1056-3911-10-00549-7},
      review={\MR{2629598}},
}

\bib{DS18}{article}{
      author={Dinh, Tien-Cuong},
      author={Sibony, Nessim},
       title={Density of positive closed currents, a theory of non-generic intersections},
        date={2018},
        ISSN={1056-3911},
     journal={J. Algebraic Geom.},
      volume={27},
      number={3},
       pages={497\ndash 551},
         url={https://doi.org/10.1090/jag/711},
      review={\MR{3803606}},
}

\bib{DY25}{unpublished}{
      author={Dinh, Tien-Cuong},
      author={Yap, Jit~Wu},
       title={Lower bounds for {G}alois orbits of periodic points for polarized endomorphisms},
        date={2025},
         url={https://arxiv.org/abs/2512.02343v1},
        note={Preprint, arXiv:2512.02343v1 [math.NT]},
}

\bib{Flo14}{unpublished}{
      author={Flossmann, Simon},
       title={Tropical intersection theory on {$\mathbb{R}^n$}},
        date={2014},
         url={https://arxiv.org/abs/1405.5018},
        note={Preprint, arXiv:1405.5018},
}

\bib{FS97}{article}{
      author={Fulton, William},
      author={Sturmfels, Bernd},
       title={Intersection theory on toric varieties},
        date={1997},
        ISSN={0040-9383},
     journal={Topology},
      volume={36},
      number={2},
       pages={335\ndash 353},
         url={https://doi.org/10.1016/0040-9383(96)00016-X},
      review={\MR{1415592}},
}

\bib{GKM09}{article}{
      author={Gathmann, Andreas},
      author={Kerber, Michael},
      author={Markwig, Hannah},
       title={Tropical fans and the moduli spaces of tropical curves},
        date={2009},
     journal={Compos. Math.},
      volume={145},
      number={1},
       pages={173\ndash 195},
}

\bib{Gub16}{incollection}{
      author={Gubler, Walter},
       title={Forms and currents on the analytification of an algebraic variety (after {C}hambert-{L}oir and {D}ucros)},
        date={2016},
   booktitle={Nonarchimedean and tropical geometry ({M}. {B}aker and {S}. {P}ayne, eds.)},
      editor={Baker, Matthew},
      editor={Payne, Sam},
      series={Simons Symp.},
   publisher={Springer, [Cham]},
       pages={1\ndash 30},
        note={DOI \url{https://doi.org/10.1007/978-3-319-30945-3_1}},
      review={\MR{3700066}},
}

\bib{GK17}{article}{
      author={Gubler, Walter},
      author={K\"{u}nnemann, Klaus},
       title={A tropical approach to nonarchimedean {A}rakelov geometry},
        date={2017},
        ISSN={1937-0652},
     journal={Algebra Number Theory},
      volume={11},
      number={1},
       pages={77\ndash 180},
         url={https://doi.org/10.2140/ant.2017.11.77},
      review={\MR{3602767}},
}

\bib{Kat12}{article}{
      author={Katz, Eric},
       title={Tropical intersection theory from toric varieties},
        date={2012},
     journal={Collect. Math.},
      volume={63},
      number={1},
       pages={29\ndash 44},
         url={https://doi.org/10.1007/s13348-010-0014-8},
}

\bib{Lag12}{article}{
      author={Lagerberg, Aron},
       title={Super currents and tropical geometry},
        date={2012},
        ISSN={0025-5874},
     journal={Math. Z.},
      volume={270},
      number={3-4},
       pages={1011\ndash 1050},
         url={https://doi.org/10.1007/s00209-010-0837-8},
      review={\MR{2892935}},
}

\bib{MS15}{book}{
      author={Maclagan, Diane},
      author={Sturmfels, Bernd},
       title={Introduction to tropical geometry},
      series={Graduate Studies in Mathematics},
   publisher={American Mathematical Society, Providence, RI},
        date={2015},
      volume={161},
        ISBN={978-0-8218-5198-2},
         url={https://doi.org/10.1090/gsm/161},
      review={\MR{3287221}},
}

\bib{Mih23}{article}{
      author={Mihatsch, Andreas},
       title={On tropical intersection theory},
        date={2023},
     journal={Selecta Math. (N.S.)},
      volume={29},
       pages={Paper No. 17},
         url={https://doi.org/10.1007/s00029-022-00818-7},
}

\bib{Mik06}{incollection}{
      author={Mikhalkin, Grigory},
       title={Tropical geometry and its applications},
        date={2006},
   booktitle={International congress of mathematicians. vol. ii},
   publisher={European Mathematical Society},
     address={Z\"urich},
       pages={827\ndash 852},
         url={https://doi.org/10.4171/022-2/40},
      review={\MR{2275625}},
}

\bib{Sta16}{article}{
      author={Stanley, Richard~P.},
       title={{S}mith normal form in combinatorics},
        date={2016},
     journal={J. Combin. Theory Ser. A},
      volume={144},
       pages={476\ndash 495},
         url={https://doi.org/10.1016/j.jcta.2016.06.013},
}

\bib{Tru13}{article}{
      author={Truong, Tuyen~Trung},
       title={Pull-back of currents by meromorphic maps},
        date={2013},
     journal={Bull. Soc. Math. France},
      volume={141},
      number={4},
       pages={517\ndash 555},
}

\end{biblist}
\end{bibdiv}

\end{document}